\documentclass[12pt]{amsart}

\usepackage{color}
\usepackage{graphicx,graphics}
\usepackage{fullpage,amssymb,amsfonts,amsmath,amstext,amsthm,amscd,enumitem,verbatim,orcidlink}
\usepackage[T1]{fontenc}
\usepackage{lmodern}
\usepackage{tikz}
\usepackage{hyperref}

\newtheorem{theorem}{Theorem}[section]

\newtheorem{lemma}[theorem]{Lemma}
\newtheorem{proposition}[theorem]{Proposition}
\newtheorem{corollary}[theorem]{Corollary}
\newtheorem{question}[theorem]{Question}

\theoremstyle{definition}
\newtheorem{remark}[theorem]{Remark}
\theoremstyle{plain}

\newcommand{\Z}{\mathbb{Z}}
\newcommand{\Hp}{\mathbb{H}}
\newcommand{\R}{\mathbb{R}}
\newcommand{\N}{\mathbb{N}}
\newcommand{\C}{\mathbb{C}}
\newcommand{\Sph}{\mathbb{S}}
\newcommand{\F}{\mathcal{F}}
\newcommand{\J}{\mathcal{J}}
\newcommand{\Br}{\mathcal{B}}
\newcommand{\LF}{\mathrm{LF}}
\DeclareMathOperator{\diam}{diam}
\DeclareMathOperator{\dist}{dist}
\DeclareMathOperator{\sgn}{sgn}
\DeclareMathOperator{\id}{id}

\newcommand{\PC}{\mathcal{P}}
\newcommand{\cA}{\mathcal{A}}

\DeclareMathOperator{\dil}{dil}
\newcommand{\Q}{\mathbb{Q}}
\newcommand{\hf}{\widehat f}

\numberwithin{equation}{section}

\begin{document}
\date{23 November 2026}

\title[Quasicircles and line segments as Julia sets]{Quasicircles are not Julia sets\\ in higher dimensions, but line segments are}
\author{Alastair N. Fletcher\,\orcidlink{0000-0003-1942-6928}}
\address{School of Mathematical and Statistical Sciences, Northern Illinois University, DeKalb, IL 60115-2888, USA}
\email{afletcher@niu.edu}

\author{Gaven J. Martin}
\address{Institute for Advanced Study, Massey University, Auckland, New Zealand}
\email{g.j.martin@massey.ac.nz}

\begin{abstract}
We show that if the Julia set of a uniformly quasiregular map of $\Sph^n$, $n\ge3$, is a topological circle $C$, then no subarc of $C$ is of bounded turning, that is, $C$ contains no quasi-arc. Consequently no quasicircle, and in particular no round circle, is the Julia set of a uniformly quasiregular map in dimension at least three, in contrast with the plane. Arcs behave differently. For every $n\ge2$ we construct a uniformly quasiregular map of $\Sph^n$ whose Julia set is a line segment. The difference is topological. The complement of a circle carries a linking class which the map must preserve, and this forces it to be a parabolic basin, while the complement of an arc has trivial reduced homology and can be an attracting basin. We describe the dynamics that a map with circle Julia set $C$ would have. It is a local homeomorphism near $C$, its restriction to $C$ is topologically conjugate to $z\mapsto z^{\pm d}$, where $d$ is the degree, and orbits in the complement approach a parabolic fixed point $q\in C$ tangentially to $C$. They are locked by quasisymmetry to nearby points of $C$, which move away from $q$, and this forces $C$ to fold back on itself. We also show that $C$ is locally flat at every point or at none.
\end{abstract}


\maketitle

\section{Introduction and results}

Let $f\colon\Sph^n\to\Sph^n$, $n\ge2$, be uniformly quasiregular (uqr): non-injective, with $K(f^k)\le K$ for some $K$ and all $k\ge1$. Here $K(g)$ denotes the maximal dilatation of a quasiregular map $g$, that is, the larger of its outer and inner dilatations $K_O(g)$ and $K_I(g)$. The Fatou set $\F(f)$ is the set where the iterates form a normal family, and the Julia set is $\J(f)=\Sph^n\setminus\F(f)$. See \cite[Ch.~21]{IM} for the basic theory. In dimension two, uqr maps are quasiconformally conjugate to rational maps, so every Julia set of a rational map occurs. In dimension $n\ge3$ the known Julia sets are the whole sphere (Latt\`es-type maps \cite{May97}), round spheres and quasispheres of dimension $n-1$ (power-type maps \cite{May97,FM20}), closed discs of dimension $n-1$ (Chebyshev-type maps \cite{May98}, see also \cite{FM20}), Cantor sets, including wild ones \cite{IM96,Pel99,FW,FS,FSV}, and Cantor sets of spheres \cite{FM26}. It is natural to ask which continua can be Julia sets. Here we study the two simplest candidates, arcs and topological circles.

In the plane the unit circle is the Julia set of $z\mapsto z^d$, and of every Blaschke product of degree $d\ge2$ with a parabolic fixed point on the circle which has an attracting petal in each of the two complementary discs. The segment $[-2,2]$ is the Julia set of the Chebyshev polynomial $z\mapsto z^2-2$. Our main results are that in higher dimensions no quasicircle is the Julia set of a uniformly quasiregular map, while a line segment is one in every dimension. Recall that an arc or a topological circle $\gamma$ in a metric space, in which we write $|a-c|$ for the distance, is of \emph{bounded turning} if there is $\beta\ge1$ such that any two points $a,c\in\gamma$ are the endpoints of a subarc of $\gamma$ of diameter at most $\beta|a-c|$. On $\Sph^n$ we use the chordal metric.

\begin{theorem}\label{thm:main}
Let $n\ge3$ and let $f\colon\Sph^n\to\Sph^n$ be uniformly quasiregular. If $\J(f)$ is a topological circle $C$, then no subarc of $C$ with more than one point is of bounded turning. In particular $C$ is not of bounded turning.
\end{theorem}

In $\R^n$, and hence in $\Sph^n$, the arcs of bounded turning are the \emph{quasi-arcs}, that is, the quasisymmetric images of $[0,1]$, and the circles of bounded turning are the quasisymmetric images of $\Sph^1$ \cite{TV}. Quasiconformal homeomorphisms of $\Sph^n$ are quasisymmetric, and chord-arc curves, for instance regularly embedded $C^1$ curves, are of bounded turning. So Theorem~\ref{thm:main} has the following consequence.

\begin{corollary}\label{cor:qc}
Let $n\ge3$. None of the following is the Julia set of a uniformly quasiregular map of $\Sph^n$: a round circle; the image of a round circle under a quasiconformal homeomorphism of $\Sph^n$; more generally, a quasisymmetric image of $\Sph^1$; a chord-arc circle, in particular a regularly embedded $C^1$ circle, knotted or not. Moreover, a topological circle which is such a Julia set contains no quasi-arc. In particular it contains no regularly embedded $C^1$ arc, and it has no subarc in common with a quasicircle.
\end{corollary}

For example, a circle which is smooth except at a single cusp is not of bounded turning, and it is excluded because it contains a smooth arc. For arcs the situation is different.

\begin{theorem}\label{thm:seg}
Let $n\ge2$ and let $L=\{se_1:-1\le s\le1\}\subset\R^n$, where $e_1=(1,0,\dots,0)$. There is a uniformly quasiregular map $\hf\colon\Sph^n\to\Sph^n$ of degree two such that:
\begin{enumerate}
\item[\textup{(1)}] $\J(\hf)=L$, and $\hf(se_1)=(2|s|-1)e_1$ for $-1\le s\le1$.
\item[\textup{(2)}] $\hf$ coincides with a similarity of ratio $2$ near each point of $L\setminus\{0\}$, and $L\cap\Br_{\hf}=\{0\}$.
\item[\textup{(3)}] $\Sph^n\setminus L$ is the basin of an attracting fixed point of $\hf$.
\end{enumerate}
Consequently, for every quasiconformal homeomorphism $h$ of $\Sph^n$, the arc $h(L)$ is the Julia set of the uniformly quasiregular map $h\circ\hf\circ h^{-1}$.
\end{theorem}

So the obstruction in Theorem~\ref{thm:main} is not that the Julia set is one-dimensional. The complement of a circle carries a linking class which the map must preserve (Theorem~\ref{thm:A}(2) below), and this rules out the attracting basin on which the construction of Theorem~\ref{thm:seg} depends. The complement of an arc has trivial reduced homology. There is a second difference. A circle Julia set never meets the branch set (Theorem~\ref{thm:A}(1)), whereas an arc Julia set always does, exactly at the turning points of the map on the arc (Proposition~\ref{prop:arc}).

Theorem~\ref{thm:main} does not decide whether a circle can be a Julia set at all. A circle that is one would have to fold back on itself at arbitrarily small scales near a fixed point of the map, in the sense of Theorem~\ref{thm:approach}(4), and the dynamics spreads this over the whole circle. We return to this in Section~\ref{sec:remarks}.

The proof of Theorem~\ref{thm:main} goes through a description of the dynamics that a uqr map with a circle Julia set would have, which we now state. Throughout, $\Br_f$ denotes the branch set of $f$, and for a topological circle $C\subset\Sph^n$ we write $\Omega=\Sph^n\setminus C$. We use two groups attached to $C$. The first is $H_{n-2}(\Omega)$, the singular homology of $\Omega$ in degree $n-2$ with integer coefficients. Its elements are represented by $(n-2)$-dimensional cycles in $\Omega$, and two cycles represent the same class if their difference bounds in $\Omega$. For $n=3$ these are closed loops in the complement of $C$, and the typical example is a small loop going once around $C$. The second is $\check H^1(C)$, the first \v Cech cohomology group of $C$. Since $C$ is homeomorphic to $\Sph^1$ this is just $H^1(\Sph^1)\cong\Z$, and it does not depend on how $C$ sits in $\Sph^n$. \v Cech cohomology appears only because Alexander duality for an arbitrary compact subset of $\Sph^n$, which may be wildly embedded, is stated in terms of it. Alexander duality gives
\[
H_{n-2}(\Omega)\cong\check H^1(C)\cong\Z ,
\]
and the isomorphism sends a cycle in $\Omega$ to its linking number with $C$. So a class in $H_{n-2}(\Omega)$ records how many times a cycle winds around $C$, and no other information.

\begin{theorem}\label{thm:A}
Let $f\colon\Sph^n\to\Sph^n$, $n\ge3$, be uniformly quasiregular of degree $d\ge2$ whose Julia set is a topological circle $C$. Then:
\begin{enumerate}
\item[\textup{(1)}] $C\cap\Br_f=\emptyset$, so $f$ is a local homeomorphism near $C$, and $f|_C\colon C\to C$ is a covering map of degree $\delta$ with $|\delta|=d$. Moreover $f|_C$ is topologically conjugate to $z\mapsto z^{\delta}$ on the unit circle.
\item[\textup{(2)}] $f_*$ acts on $H_{n-2}(\Omega)\cong\Z$ as multiplication by $\sgn\delta=\pm1$.
\item[\textup{(3)}] $\Omega$ is the Fatou set. It is connected and completely invariant, $f|_\Omega\colon\Omega\to\Omega$ is proper of degree $d$, and $\Omega$ is a parabolic basin: there is a fixed point $q\in C$ with $f^k\to q$ locally uniformly on $\Omega$.
\item[\textup{(4)}] Every periodic point of $f$ lies on $C$. For every $m\ge1$, $f^m$ has exactly $|\delta^m-1|$ fixed points.
\item[\textup{(5)}] $\Br_f$ is a nonempty compact subset of $\Omega$, and the closure of its forward orbit $\bigcup_{k\ge1}f^k(\Br_f)$ meets $C$ only at $q$.
\end{enumerate}
\end{theorem}

The parabolic point $q$ is the only obstruction to expansion. We say that a fixed point $p$ of a uqr map $g$ is \emph{repelling} if $g$ is injective on a neighbourhood of $p$ and $p$ is an attracting fixed point of the local inverse $g^{-1}$, that is, the iterates $(g^{-1})^j$ are defined on a neighbourhood $N$ of $p$ and converge to $p$ uniformly on $N$ (compare \cite[Section~4.3]{HMM}). A periodic point of period $m$ is repelling if it is a repelling fixed point of $f^m$.

\begin{theorem}\label{thm:rep}
In the situation of Theorem~\ref{thm:A}, let $q$ be the parabolic fixed point.
\begin{enumerate}
\item[\textup{(1)}] For every compact $X\subset C\setminus\{q\}$ there is $r>0$ such that, for every $x\in X$ and every $k\ge1$, the set $f^{-k}(B(x,r))$ is the disjoint union of $d^k$ open sets each mapped homeomorphically onto $B(x,r)$ by $f^k$, and the diameters of these sets tend to $0$ as $k\to\infty$, uniformly in $x\in X$.
\item[\textup{(2)}] Every periodic point of $f$ other than $q$ is repelling.
\item[\textup{(3)}] Repelling periodic points are dense in $C$.
\end{enumerate}
\end{theorem}

Thus $f$ is expanding on $C\setminus\{q\}$, and $q$ is topologically repelling along $C$ but attracting on $\Omega$, exactly as for a Blaschke product with a parabolic fixed point on the unit circle. Part (3) also follows from a theorem of Siebert \cite[Satz 4.3.6]{Si}, see \cite{OP}, since by Theorem~\ref{thm:A}(5) the Julia set is not contained in the closure of the forward orbit of the branch set. The direct argument given in Section~\ref{sec:rep} yields (1) and (2) as well.

So far the picture is that of the planar model. The next result is where the dimension enters, and it is the opposite of what happens in the plane. For $\zeta\mapsto\zeta-1/\zeta$ on the upper half-plane, orbits approach the parabolic point $\infty$ along the imaginary axis, non-tangentially to the Julia set, with hyperbolic step tending to zero. In dimension $n\ge3$ the linking class of Theorem~\ref{thm:A}(2) forbids both.

\begin{theorem}\label{thm:approach}
In the situation of Theorem~\ref{thm:A}, fix a stereographic chart in which $q=0$ and the point at infinity lies in $\Br_f$, a normalisation which is convenient in the proofs. Then $C$ is a compact subset of $\R^n$. Let $|\cdot|$, $\dist$ and balls be Euclidean. Let $U=B(0,r_U)$ be a ball on which $f$ is injective and whose image $f(U)$ is bounded.
\begin{enumerate}
\item[\textup{(1)}] \emph{Neutrality.} There is $H\ge1$, depending only on $n$ and the dilatation bound $K$, such that if $0<\rho<r_U/2$, $m\ge1$ and $f^i(B(0,2\rho))\subset U$ for $0\le i<m$, then $\rho/H\le|f^m(x)|\le H\rho$ whenever $|x|=\rho$.
\item[\textup{(2)}] \emph{Tangential approach.} $\dist(f^k(x),C)/|f^k(x)|\to0$ as $k\to\infty$, uniformly for $x$ in compact subsets of $\Omega$.
\item[\textup{(3)}] \emph{Positive step.} For every $x\in\Omega$ there are $c_x>0$ and $k_1$ such that $|f^{k+1}(x)-f^k(x)|\ge c_x\,\dist(f^k(x),C)$ for all $k\ge k_1$. Hence the quasihyperbolic distance in $\R^n\setminus C$ between $f^k(x)$ and $f^{k+1}(x)$ is at least $\log(1+c_x)$ for all $k\ge k_1$.
\item[\textup{(4)}] \emph{Locking and folding.} Suppose that $\delta>0$, and let $\theta$ be the angular coordinate defined in Section~\ref{sec:fat} on an open subarc $\Sigma$ of $C$ which contains $q$. It satisfies $\theta(q)=0$, and $\theta(f(c))=\delta\,\theta(c)$ for $c\in C$ near $q$. For every $x\in\Omega$ there is $C_x$ such that, for all large $k$, $C_x^{-1}|f(c)-c|\le\dist(f^k(x),C)\le C_x|f(c)-c|$ for every point $c\in C$ nearest to $f^k(x)$. Moreover there is a constant $C_3$, depending on $f$ and the chart, such that for every $M\ge1$ and every $\varepsilon>0$ there are $a,c\in\Sigma\setminus\{q\}$ with $|a|,|c|<\varepsilon$,
\[
|a-c|\le C_3\,|f(c)-c|\qquad\text{and}\qquad|\theta(a)|\ge\delta^M|\theta(c)| .
\]
\end{enumerate}
\end{theorem}

If $\delta<0$, part (4) applies to $f^2$, which has the same Julia set and the same parabolic point. In words: the points $a$ and $c$ of (4) are within a bounded number of steps of the dynamics of each other in space, but at least $M$ steps apart along $C$, or on opposite sides of $q$. Since $\Br_f$ is a compact subset of $\Omega$, part (2) shows in particular that the forward orbit of the branch set approaches $q$ tangentially to $C$. Theorem~\ref{thm:main} follows from the construction behind (4), a count of returns (Lemma~\ref{lem:return}), and the fact that a suitable iterate of $f$ maps a piece of any given subarc of $C$ quasiconformally onto a neighbourhood of $q$ in $C$.

The heuristic behind Theorem~\ref{thm:approach} is this. The complement of a round circle is conformally $\mathbb H^2\times\Sph^{n-2}$, the map has degree one in the $\Sph^{n-2}$ direction because $f_*=\pm1$ on $H_{n-2}(\Omega)$, and uniform quasiregularity then forces sets that wrap around the $\Sph^{n-2}$ factor to keep their shape. They cannot shrink towards $q$ on their own, as they do in the suspended Blaschke model. They can only be carried, and the only thing available to carry them is $C$, which is going the other way. This is explained in more detail in the outline at the start of Section~\ref{sec:fat}.

We also record a result on the topology of $C$. Recall that $C$ is \emph{locally flat} at $x\in C$ if $x$ has a neighbourhood $U$ with $(U,U\cap C)$ homeomorphic to $(\R^n,\R)$.

\begin{theorem}\label{thm:C}
In the situation of Theorem~\ref{thm:A}, either $C$ is locally flat at every point, or $C$ is locally flat at no point. In the first case $C$ is unknotted: for $n=3$ it is a tame unknotted circle, and for $n\ge4$ it is the image of a round circle under a homeomorphism of $\Sph^n$.
\end{theorem}

Both alternatives occur topologically, at least in $\Sph^3$, where simple closed curves which are wild at every point are found in \cite{Bi56}. Theorem~\ref{thm:C} says that a mixture, a circle that is wild at some points but not others, cannot be a Julia set. By Theorem~\ref{thm:main}, in either case $C$ contains no arc of bounded turning.

The starting point for all of this is that $C$ does not meet the branch set of $f$. This comes from a classical bound on the local index \cite[Corollary III.5.9]{Ri}: for $n\ge3$, the infimum of the local index of a quasiregular map $g$ over a continuum with more than one point in its branch set is less than $n^{n-1}K_I(g)$. Applied to the iterates of $f$, it shows that the branch set of a uniformly quasiregular map contains no forward invariant continuum with more than one point (Lemma~\ref{lem:index}). There is no such bound at a single point: the uqr power maps of Mayer \cite{May97} have a superattracting fixed point $x_0$ with $i(x_0,f^k)=(\deg f)^k\to\infty$, while $K(f^k)$ stays bounded.

The paper is organised as follows. Section~\ref{sec:prelim} collects what we use. Sections~\ref{sec:lemmas} and \ref{sec:A} prove Theorem~\ref{thm:A}, and Section~\ref{sec:rep} proves Theorem~\ref{thm:rep}. Sections~\ref{sec:fat} and \ref{sec:lock} contain the proofs of Theorems~\ref{thm:approach} and \ref{thm:main}, and Section~\ref{sec:fat} begins with an outline of both. Section~\ref{sec:C} proves Theorem~\ref{thm:C}. Section~\ref{sec:arcs} treats arcs and proves Theorem~\ref{thm:seg}. Section~\ref{sec:remarks} discusses traps and states the question that remains open.

\section{Preliminaries}\label{sec:prelim}

Throughout, $\chi$ denotes the chordal metric on $\Sph^n=\R^n\cup\{\infty\}$, and $B(x,r)$ a chordal ball. Diameters are chordal unless stated otherwise. The exceptions are Sections~\ref{sec:fat} and \ref{sec:lock}, where we work in a fixed stereographic chart with its Euclidean metric, and the construction in Section~\ref{sec:arcs}, where norms, balls and distances are Euclidean.

\subsection{Local index}
A nonconstant quasiregular map $f$ is open, discrete and sense preserving. We write $i(x,f)$ for its local index at $x$. We have $i(x,f)\ge1$, with $i(x,f)\ge2$ exactly on $\Br_f$, and $i(x,g\circ f)=i(x,f)\,i(f(x),g)$. The branch set $\Br_f$ is closed, and $\Br_f$ and $f(\Br_f)$ have topological dimension at most $n-2$ \cite{Ch,Va66}, \cite[I.4]{Ri}. In particular they have empty interior. If $\Br_f$ is nonempty, then $f(\Br_f)$ has positive $(n-2)$-dimensional Hausdorff measure \cite{MRV71}, \cite[III.5]{Ri}. So for $n\ge3$ a nonempty branch set is an infinite set.

For $x$ in the domain and small $r>0$, the $x$-component $U(x,f,r)$ of $f^{-1}(B(f(x),r))$ is a \emph{normal neighbourhood}: $f|_U\colon U\to B(f(x),r)$ is proper, $U\cap f^{-1}(f(x))=\{x\}$, and $\sum_{z\in U\cap f^{-1}(y)}i(z,f)=i(x,f)$ for every $y\in B(f(x),r)$ \cite[I.4]{Ri}. If $i(x,f)=1$, then $f|_U$ is a homeomorphism onto $B(f(x),r)$. If $W$ is open, $g\colon W\to\Sph^n$ is a local homeomorphism which is proper onto its image, and $g(W)$ is connected, then $g$ is a covering map onto $g(W)$. If moreover $g(W)$ is a ball, then $g$ maps each component of $W$ homeomorphically onto it.

For $n\ge3$ the local index cannot be large on a whole continuum \cite[Corollary III.5.9]{Ri}. If $g\colon D\to\R^n$ is a nonconstant quasiregular map on a domain $D\subset\R^n$, $n\ge3$, and $F\subset\Br_g$ is a continuum with more than one point, then
\begin{equation}\label{eq:martio}
\inf_{x\in F}i(x,g)<n^{n-1}K_I(g).
\end{equation}
The value of the constant plays no role below. We use only that the infimum is bounded in terms of $n$ and $K_I(g)$.

\subsection{Normal families}
By Rickman's Picard theorem \cite[IV.2]{Ri} there is an integer $q(n,K)$ such that every nonconstant $K$-quasiregular map $\R^n\to\Sph^n$ omits at most $q(n,K)$ points. We use the corresponding Montel theorem, which is due to Miniowitz \cite{Mi}. See also \cite[IV]{Ri}.

\begin{theorem}[Miniowitz]\label{thm:Mi}
Let $\mathcal G$ be a family of $K$-quasiregular maps from a domain $D\subset\R^n$ into $\Sph^n$. If all $g\in\mathcal G$ omit a common set of $q(n,K)+1$ points, then $\mathcal G$ is normal.
\end{theorem}

We also recall that a locally uniform limit of $K$-quasiconformal maps $D\to\Sph^n$ is either $K$-quasiconformal, or constant, or a map onto two points \cite[21.1 and 37.2]{Va}. The last case cannot occur for a continuous map on a domain, so the limit is $K$-quasiconformal or constant.

\subsection{Uniformly quasiregular maps}
Let $f$ be uqr of degree $d\ge2$ on $\Sph^n$. Then $\J(f)$ is nonempty, compact and completely invariant \cite{IM,HMM}. By Theorem~\ref{thm:Mi}, if $W$ is open and meets $\J(f)$, then
\begin{equation}\label{eq:blowup}
\Sph^n\setminus\bigcup_{k\ge0}f^k(W)\ \text{has at most $q(n,K)$ points.}
\end{equation}
The next lemma is the form in which we use \eqref{eq:martio}.

\begin{lemma}\label{lem:index}
Let $f$ be uqr on $\Sph^n$, $n\ge3$, and let $K$ bound the dilatations of all iterates of $f$. For every $k\ge1$, the set $\{x:i(x,f^k)\ge n^{n-1}K\}$ contains no continuum with more than one point. In particular, if $F\subset\Sph^n$ is a continuum with more than one point and $f(F)\subset F$, then $F\not\subset\Br_f$.
\end{lemma}

\begin{proof}
Let $k\ge1$ and suppose that $F$ is a continuum with more than one point on which $i(\cdot,f^k)\ge n^{n-1}K$. Then $F\subset\Br_{f^k}$. Since $\Br_{f^k}$ and $f^k(\Br_{f^k})$ have empty interior, neither $F$ nor $f^k(F)$ is all of $\Sph^n$. Composing $f^k$ on each side with a rotation of the sphere, which changes neither local indices nor dilatations, we may assume that $\infty\notin F$ and $\infty\notin f^k(F)$. Let $D$ be the component of $\R^n\setminus f^{-k}(\infty)$ which contains $F$. Then $f^k\colon D\to\R^n$ is a nonconstant quasiregular map with $K_I(f^k)\le K$, and \eqref{eq:martio} gives a point of $F$ at which $i(\cdot,f^k)<n^{n-1}K$, a contradiction.

For the last statement, suppose that $F\subset\Br_f$ and $f(F)\subset F$. For $x\in F$ the points $x,f(x),\dots,f^{k-1}(x)$ all lie in $\Br_f$, so $i(x,f^k)\ge2^k$ by the multiplicativity of the index. Since $2^k\ge n^{n-1}K$ for large $k$, this contradicts the first statement.
\end{proof}

We also need the classification of invariant Fatou components.

\begin{theorem}[Hinkkanen--Martin--Mayer {\cite[Proposition 4.6 and the proof of Proposition 4.9]{HMM}}, see also \cite{HM} and {\cite[Theorem 1.4]{Fl}}]\label{thm:HMM}
Let $g$ be uqr of degree at least $2$ on $\Sph^n$ and let $U$ be a Fatou component with $g(U)\subset U$. Then exactly one of the following holds.
\begin{enumerate}
\item[\textup{(a)}] $U$ is the basin of an attracting or superattracting fixed point $x_0\in U$: $g^k\to x_0$ locally uniformly on $U$.
\item[\textup{(b)}] $U$ is a parabolic basin: every locally uniform limit of a subsequence of $(g^k|_U)$ is a constant $x_0\in\partial U$, and each such $x_0$ is a fixed point of $g$.
\item[\textup{(c)}] Some locally uniform limit of a subsequence of $(g^k|_U)$ is non-constant. In this case $g|_U$ is a homeomorphism of $U$ onto itself.
\end{enumerate}
\end{theorem}

This is what the arguments of \cite{HMM} give, although it is stated there in a slightly different form. If some subsequence converges locally uniformly on $U$ to a constant in $U$, then (a) holds by \cite[Proposition 4.6]{HMM}. If some limit function is non-constant, then the second part of the proof of \cite[Proposition 4.9]{HMM}, which uses only that one limit function is non-constant, shows that $g|_U$ is a homeomorphism of $U$ onto itself. In the remaining case every limit function is a constant in $\partial U$. In \cite[Definition 4.8]{HMM} a parabolic basin is defined by the existence of one sequence of iterates which converges to a boundary fixed point, and a rotation domain is a component on which $g$ generates a compact group, which is what the proof establishes when all limit functions are non-constant. We do not need this distinction, because in our applications $g|_U$ is not injective, so that (c) does not occur.

In case (b), that each limit $x_0$ is a fixed point is immediate: if $g^{k_j}\to x_0$ locally uniformly on $U$, then $g^{k_j+1}=g\circ g^{k_j}\to g(x_0)$ and $g^{k_j+1}=g^{k_j}\circ g\to x_0$. It is not asserted in (b) that the full sequence $(g^k|_U)$ converges. This is proved in \cite[Theorem 1.4]{Fl} when $U$ is a uniform domain with uniformly perfect boundary. In our situation full convergence follows from the finiteness of the set of fixed points.

\begin{lemma}\label{lem:fullconv}
Let $g$ and $U$ be as in Theorem~\ref{thm:HMM}(b), and suppose that $g$ has only finitely many fixed points in $\partial U$. Then there is a fixed point $q\in\partial U$ with $g^k\to q$ locally uniformly on $U$.
\end{lemma}

\begin{proof}
Let $F\subset\partial U$ be the finite set of fixed points. Fix $x\in U$ and let $\Lambda$ be the set of accumulation points of $(g^k(x))_{k\ge0}$. If $g^{k_j}(x)\to c$, then by normality a further subsequence of $(g^{k_j}|_U)$ converges locally uniformly to a constant, which must be $c$, and $c\in F$ by (b). So $\Lambda\subset F$.

Next, $\chi(g^{k+1}(x),g^k(x))\to0$. Otherwise there are $\varepsilon>0$ and $k_j\to\infty$ with
\[
\chi(g^{k_j+1}(x),g^{k_j}(x))\ge\varepsilon.
\]
Passing to a subsequence, $g^{k_j}\to c$ locally uniformly on $U$ for a constant $c\in F$, and then $g^{k_j+1}=g\circ g^{k_j}\to g(c)=c$, a contradiction. A sequence in a compact metric space whose consecutive distances tend to zero has a connected set of accumulation points (if $\Lambda=\Lambda_1\sqcup\Lambda_2$ with $\dist(\Lambda_1,\Lambda_2)=\eta>0$, the sequence passes infinitely often from the $\eta/3$-neighbourhood of $\Lambda_1$ to that of $\Lambda_2$ in steps of length less than $\eta/3$, so it accumulates outside both neighbourhoods). Since $\Lambda$ is a connected subset of the finite set $F$, it is a single point $q_x$, and $g^k(x)\to q_x$.

Finally, if $g^{k_j}\to c$ locally uniformly on $U$, then $c=q_x$ for every $x\in U$, so $q_x=:q$ is independent of $x$, and every subsequence of $(g^k|_U)$ has a further subsequence converging locally uniformly to $q$. Hence $g^k\to q$ locally uniformly on $U$.
\end{proof}

\subsection{Circle maps}
Let $E_\delta(z)=z^\delta$ on $\Sph^1$, $|\delta|\ge2$. By a theorem of Shub \cite{Sh}, see \cite[Proposition 2.4.9]{KH}, every covering map $\varphi\colon\Sph^1\to\Sph^1$ of degree $\delta$ is semiconjugate to $E_\delta$: there is a continuous monotone surjection $h\colon\Sph^1\to\Sph^1$ of degree one with $h\circ\varphi=E_\delta\circ h$. The fibres of $h$ are points or closed arcs. The map $E_\delta$ has exactly $|\delta^m-1|$ points of period dividing $m$, and $E_\delta^m(I)=\Sph^1$ for every arc $I$ and all large $m$.

\subsection{Topology}
All homology and cohomology groups have integer coefficients. A continuous map $\varphi\colon X\to Y$ sends a singular chain $\sigma$ in $X$ to the chain $\varphi_\#\sigma$ in $Y$, obtained by composing each singular simplex with $\varphi$. This takes cycles to cycles and boundaries to boundaries, so it induces homomorphisms $\varphi_*\colon H_k(X)\to H_k(Y)$ with $\varphi_*[\sigma]=[\varphi_\#\sigma]$. On cohomology the induced homomorphisms go the other way, $\varphi^*\colon H^k(Y)\to H^k(X)$. The two are related by $\langle\varphi^*\alpha,x\rangle=\langle\alpha,\varphi_*x\rangle$, where $\langle\alpha,x\rangle\in\Z$ is the Kronecker pairing, the value of a cocycle representing $\alpha$ on a cycle representing $x$. If $\varphi$ is proper, then it also induces $\varphi^*$ on compactly supported cohomology. When a group is isomorphic to $\Z$, an endomorphism of it is multiplication by an integer. For example, $f_*$ acts on $H_{n-2}(\Omega)\cong\Z$ as multiplication by an integer $m_f$, and $m_f$ is the linking number with $C$ of the image under $f$ of a cycle which links $C$ once.

For a topological circle $C\subset\Sph^n$, $n\ge3$, Alexander duality identifies the reduced homology group $\widetilde H_i(\Sph^n\setminus C)$ with the reduced \v Cech cohomology group of $C$ in degree $n-1-i$, so $\Omega=\Sph^n\setminus C$ is connected, $H_{n-2}(\Omega)\cong\check H^1(C)\cong\Z$, and all other reduced homology groups of $\Omega$ vanish \cite[VI.8]{Br}.

For compactly supported cohomology we use Alexander--Spanier (equivalently \v Cech) cohomology. For a compact Hausdorff space $X$ and a closed subset $Y$ there is a long exact sequence
\begin{equation}\label{eq:les}
\cdots\to H^k_c(X\setminus Y)\to\check H^k(X)\to\check H^k(Y)\to H^{k+1}_c(X\setminus Y)\to\cdots,
\end{equation}
natural with respect to maps $\varphi\colon(X,Y)\to(X',Y')$ for which $\varphi\colon X\setminus Y\to X'\setminus Y'$ is proper \cite[Ch.~6]{Sp}, \cite[V.5, VI.7]{Br}. On manifolds, compactly supported Alexander--Spanier cohomology agrees with compactly supported singular cohomology. For a connected oriented $n$-manifold $\Omega$, Poincar\'e duality gives $H^k_c(\Omega)\cong H_{n-k}(\Omega)$, and the cup product $H^{k}(\Omega)\otimes H^{n-k}_c(\Omega)\to H^n_c(\Omega)\cong\Z$ corresponds to the Kronecker pairing $H^k(\Omega)\otimes H_k(\Omega)\to\Z$. A proper map $\varphi\colon\Omega\to\Omega$ of degree $m$ induces $\varphi^*$ on compactly supported cohomology, multiplication by $m$ on $H^n_c(\Omega)$, and for a proper, discrete, open and sense preserving map $m$ is the number of preimages of a point counted with local index. Moreover $\varphi^*(\alpha\cup\beta)=\varphi^*\alpha\cup\varphi^*\beta$. The statements of this paragraph hold equally with rational coefficients, and $H^k(\Omega;\Q)=\operatorname{Hom}(H_k(\Omega;\Q),\Q)$.

For $n=3$: a circle that is locally flat at every point is tame \cite{Bi54,Mo}, a tame circle whose complement has fundamental group $\Z$ is unknotted \cite{Pa}, and complements of tame knots are aspherical, so their groups are torsion free \cite{Pa}. For $n\ge4$: a locally flat circle in $\Sph^n$ is unknotted, that is, it is the image of a round circle under a homeomorphism of $\Sph^n$, by Gluck \cite{Gl} for $n=4$ and Stallings \cite{St} for $n\ge5$.

If $\varphi\colon X\to Y$ is a proper, open and surjective map between connected manifolds, then $\varphi_*\pi_1(X)$ has finite index in $\pi_1(Y)$ \cite[Proposition 2.1]{BGHM} (a result of Walsh and Smale: for a map of nonzero degree $k$ between oriented manifolds the index divides $k$, as one sees by lifting $\varphi$ to the covering of $Y$ corresponding to $\varphi_*\pi_1(X)$ and counting preimages of a regular value).

\subsection{Quasisymmetry, modulus and bounded turning}
These are used in Sections~\ref{sec:fat} and \ref{sec:lock}, in a Euclidean chart. For each $n\ge2$ and $K\ge1$ there is a homeomorphism $\eta=\eta_{n,K}$ of $[0,\infty)$ such that every $K$-quasiconformal embedding $\varphi\colon B(x,2r)\to\R^n$ of a Euclidean ball satisfies
\begin{equation}\label{eq:qs}
|\varphi(a)-\varphi(b)|\le\eta\Bigl(\frac{|a-b|}{|a-c|}\Bigr)\,|\varphi(a)-\varphi(c)|\qquad(a,b,c\in\overline B(x,r),\ a\ne c)
\end{equation}
\cite[Theorem 2.4]{Va81}, \cite[Theorem 11.14]{He}. Two consequences are used repeatedly. Let $0<s\le r$, and let $\ell$ and $\ell^+$ be the minimum and maximum of $|\varphi(y)-\varphi(x)|$ over $|y-x|=s$. Then
\begin{equation}\label{eq:round}
B(\varphi(x),\ell)\subset\varphi(B(x,s))\subset\overline B(\varphi(x),\ell^+),\qquad \ell^+\le\eta(1)\,\ell .
\end{equation}

We write $M(\Gamma)$ for the $n$-modulus of a path family $\Gamma$ in $\R^n$. It is a conformal invariant, and the family of paths through a given point has modulus zero \cite[\S7]{Va}. If $g$ is a nonconstant quasiregular map, then $M(g\Gamma)\le K_I(g)M(\Gamma)$ (Poletsky's inequality, \cite[II.8.1]{Ri}). If $g$ is a nonconstant quasiregular map of $\Sph^n$ to itself, $\gamma\colon[0,1]\to\Sph^n$ is a path and $g(x)=\gamma(0)$, then there is a path $\alpha\colon[0,1]\to\Sph^n$ with $\alpha(0)=x$ and $g\circ\alpha=\gamma$: a maximal lift exists \cite[II.3]{Ri}, and it is defined on all of $[0,1]$ because $\Sph^n$ is compact. If $E$ and $F$ are disjoint continua in $\R^n$ and $\Gamma(E,F)$ is the family of paths joining them, then
\begin{equation}\label{eq:loewner}
M(\Gamma(E,F))\ \ge\ \phi_n\Bigl(\frac{\dist(E,F)}{\min\{\diam E,\diam F\}}\Bigr),
\end{equation}
where $\phi_n\colon(0,\infty)\to(0,\infty)$ is decreasing and $\phi_n(t)\to\infty$ as $t\to0$ \cite[\S\S10--11]{Va}, \cite[Ch.~8]{He}.

The quasihyperbolic metric $k_D$ of a proper subdomain $D\subset\R^n$ has length element $|dx|/\dist(x,\partial D)$, and satisfies \cite{GP}
\begin{equation}\label{eq:GP}
k_D(x,y)\ \ge\ \log\Bigl(1+\frac{|x-y|}{\dist(x,\partial D)}\Bigr).
\end{equation}

Bounded turning of arcs and circles was defined in the introduction. It is preserved by bi-Lipschitz changes of metric. In $\R^n$ an arc or a circle is of bounded turning if and only if it is a quasisymmetric image of $[0,1]$ or of $\Sph^1$ \cite{TV}.

\section{Lemmas on circle Julia sets}\label{sec:lemmas}

In this section $f$ is uqr of degree $d\ge2$ on $\Sph^n$, $n\ge3$, with $\J(f)=C$ a topological circle, and $\Omega=\Sph^n\setminus C$. We use $f(C)=C=f^{-1}(C)$. No tameness is assumed.

\begin{lemma}\label{lem:cover}
$f|_C\colon C\to C$ is a covering map.
\end{lemma}

\begin{proof}
Every $x\in C$ has a neighbourhood basis of open sets $N$ with $N\cap C$ an open arc: given a small ball $B\ni x$, let $A''$ be the component of $B\cap C$ containing $x$ and put $N=B\setminus(C\setminus A'')$. For such $N$ with $A=N\cap C$, the set $f(N)$ is open, so $f(N)\cap C$ is an open subset of $C$ containing $f(x)$, and $f(N)\cap C\subset f(N\cap f^{-1}(C))=f(A)$. Hence $f(x)$ is interior to $f(A)$ for every small arc $A$ around $x$: in local coordinates on $C$, $f|_C$ has no local extremum. A continuous function on an interval without interior local extrema is strictly monotone, so $f|_C$ is a local homeomorphism of $C$, hence a covering map.
\end{proof}

We write $\delta$ for the degree of the covering $f|_C$. Thus each fibre of $f|_C$ has $|\delta|$ points.

\begin{lemma}\label{lem:cofinite}
For every nonempty open arc $A\subset C$, the set $C\setminus\bigcup_{k\ge0}f^k(A)$ is finite.
\end{lemma}

\begin{proof}
Put $N=\Sph^n\setminus(C\setminus A)$, an open set with $N\cap C=A$. Since $N$ meets $\J(f)$, \eqref{eq:blowup} shows that $\Sph^n\setminus\bigcup_kf^k(N)$ is finite. As $f^{-k}(C)=C$, we have $f^k(N)\cap C=f^k(N\cap C)=f^k(A)$, and the lemma follows.
\end{proof}

\begin{lemma}\label{lem:openclosed}
$C\cap\Br_f$ is open and closed in $C$, and $i(\cdot,f)$ is locally constant on $C$. Hence $C\cap\Br_f=\emptyset$ or $C\subset\Br_f$.
\end{lemma}

\begin{proof}
Let $x\in C\cap\Br_f$, $i_0=i(x,f)\ge2$, and let $U=U(x,f,r)$ be a normal neighbourhood with $r$ so small that the component $A'$ of $B(f(x),r)\cap C$ containing $f(x)$ is an open arc evenly covered by $f|_C$ (Lemma~\ref{lem:cover}). Let $A_1,\dots,A_{|\delta|}$ be the components of $(f|_C)^{-1}(A')$, each mapped homeomorphically onto $A'$.

If $A_j\cap U\neq\emptyset$ then $A_j\subset U$: the set $A_j\cap U$ is open in $A_j$, and closed, because if $z_m\in A_j\cap U$ converge to $z\in A_j$, properness of $f|_U$ applied to the compact set $f(\{z_m\}\cup\{z\})\subset A'$ forces the $z_m$ to accumulate in $U$, i.e.\ $z\in U$. Each $A_j$ contains a point of $f^{-1}(f(x))$, and $U$ contains only $x$. So $U\cap(f|_C)^{-1}(A')$ is the single arc $A\ni x$.

For $y\in A'$ every preimage of $y$ lies in $(f|_C)^{-1}(A')$, so $f^{-1}(y)\cap U\subset A$, and $f|_A$ is injective. Thus $f^{-1}(y)\cap U$ is one point $z$, and the normal neighbourhood property gives $i(z,f)=i_0\ge2$. Hence $A\subset\Br_f$ with $i(\cdot,f)=i_0$ on $A$, and $A$ is a neighbourhood of $x$ in $C$. Since $i(\cdot,f)=1$ on the open set $\Sph^n\setminus\Br_f$, the index is locally constant on $C$.
\end{proof}

\begin{lemma}\label{lem:conj}
Suppose $C\cap\Br_f=\emptyset$. Then $|\delta|=d$, and $f|_C$ is topologically conjugate to $E_\delta$. Consequently, for every $m\ge1$ the map $f^m$ has exactly $|\delta^m-1|$ fixed points on $C$, and for every nonempty open arc $A\subset C$ there is $m$ with $f^m(A)=C$.
\end{lemma}

\begin{proof}
For $c\in C$ the fibre $f^{-1}(c)$ lies in $C$ and has $|\delta|$ points, each of index one. The indices sum to $d$, so $|\delta|=d\ge2$. Identify $C$ with $\Sph^1$ and let $h\colon C\to\Sph^1$ be Shub's monotone semiconjugacy, $h\circ f=E_\delta\circ h$ on $C$. Suppose some fibre $I=h^{-1}(\zeta_0)$ is a nondegenerate closed arc. Then $f^k(I)\subset h^{-1}(\zeta_k)$, where $\zeta_k=E_\delta^k(\zeta_0)$, so $\bigcup_{k\ge0}f^k(I)\subset h^{-1}(\{\zeta_k:k\ge0\})$. Since $h$ is surjective and $\{\zeta_k\}$ is countable, the complement of this set in $C$ is uncountable. But $I$ contains a nonempty open arc, so by Lemma~\ref{lem:cofinite} the complement of $\bigcup_kf^k(I)$ in $C$ is finite, a contradiction. Hence every fibre of $h$ is a point and $h$ is a homeomorphism. The remaining statements are transported from $E_\delta$.
\end{proof}

\begin{lemma}\label{lem:M}
$\Omega$ is connected and completely invariant, and $f|_\Omega\colon\Omega\to\Omega$ is proper of degree $d$. If $C\cap\Br_f=\emptyset$, then $f_*$ acts on $H_{n-2}(\Omega)\cong\Z$ as multiplication by $\sgn\delta$.
\end{lemma}

\begin{proof}
$\Omega$ is connected by Alexander duality, and $f(\Omega)=\Omega=f^{-1}(\Omega)$ by complete invariance of $C$. For compact $X\subset\Omega$, $f^{-1}(X)$ is compact and lies in $\Omega$, so $f|_\Omega$ is proper. Its degree is $d$ because every point has $d$ preimages counted with multiplicity, all in $\Omega$.

For the second statement, consider the sequence \eqref{eq:les} for $(X,Y)=(\Sph^n,C)$ in degree one. Since $H^1(\Sph^n)=H^2(\Sph^n)=0$ for $n\ge3$, the connecting homomorphism $\partial\colon\check H^1(C)\to H^2_c(\Omega)$ is an isomorphism, and it is natural for $f$, because $f$ maps $(\Sph^n,C)$ to itself and $f|_\Omega$ is proper. Let $\beta=\partial\gamma$, where $\gamma$ generates $\check H^1(C)\cong\Z$. The covering $f|_C$ has degree $\delta$, so $f^*\gamma=\delta\gamma$ and hence $f^*\beta=\delta\beta$.

Now $H_{n-2}(\Omega)\cong\Z$ and $H_{n-3}(\Omega)$ is free ($\Z$ if $n=3$, zero if $n\ge4$), so by the universal coefficient theorem $H^{n-2}(\Omega)=\operatorname{Hom}(H_{n-2}(\Omega),\Z)\cong\Z$, generated by $\alpha$ say, and the Kronecker pairing is perfect. By Poincar\'e duality the cup product $H^{n-2}(\Omega)\otimes H^2_c(\Omega)\to H^n_c(\Omega)\cong\Z$ is this pairing, so $\alpha\cup\beta$ generates $H^n_c(\Omega)$. Write $f^*\alpha=m_f\alpha$. Then $m_f$ is the action of $f_*$ on $H_{n-2}(\Omega)$, since $f^*\alpha=\alpha\circ f_*$. Then
\[
d\,(\alpha\cup\beta)=f^*(\alpha\cup\beta)=f^*\alpha\cup f^*\beta=m_f\delta\,(\alpha\cup\beta),
\]
so $m_f\delta=d=|\delta|$ by Lemma~\ref{lem:conj}, and $m_f=\sgn\delta$.
\end{proof}

\section{Proof of Theorem~\ref{thm:A}}\label{sec:A}

\emph{(1)} If $C\cap\Br_f\neq\emptyset$ then $C\subset\Br_f$ by Lemma~\ref{lem:openclosed}. But $C$ is a continuum with $f(C)=C$, so this contradicts Lemma~\ref{lem:index}. Thus $C\cap\Br_f=\emptyset$, and $f$ is a local homeomorphism near $C$. By Lemmas~\ref{lem:cover} and \ref{lem:conj}, $f|_C$ is a covering of degree $\delta$ with $|\delta|=d$, and it is topologically conjugate to $E_\delta$.

\emph{(2)} is Lemma~\ref{lem:M}.

\emph{(3)} Since $\J(f)=C$ does not separate $\Sph^n$, the Fatou set $\Omega$ is a single component, and Lemma~\ref{lem:M} gives the remaining structural claims. We apply Theorem~\ref{thm:HMM} to $\Omega$. Case (c) does not occur, since $f|_\Omega$ is not injective: $\Br_f$ has empty interior, so points of $\Omega\setminus f(\Br_f)$ have $d\ge2$ distinct preimages. Suppose that (a) holds, so that $f^k\to p\in\Omega$ locally uniformly. Let $\sigma$ be a singular $(n-2)$-cycle in $\Omega$ whose class generates $H_{n-2}(\Omega)$. For large $k$ the cycle $f^k_\#\sigma$ lies in a small round ball about $p$ contained in $\Omega$, so $f^k_*[\sigma]=0$. But $f^k_*[\sigma]=\pm[\sigma]\neq0$ by (2). Hence $\Omega$ is a parabolic basin in the sense of Theorem~\ref{thm:HMM}(b). The fixed points of $f$ on $C$ are those of $f|_C$, of which there are $|\delta-1|$ by (1), so Lemma~\ref{lem:fullconv} applies: there is a fixed point $q\in C$ with $f^k\to q$ locally uniformly on $\Omega$.

\emph{(4)} A periodic point $p\in\Omega$ would have $f^k(p)$ confined to a finite subset of $\Omega$, contradicting $f^k(p)\to q\in C$. So the fixed points of $f^m$ are the fixed points of $f^m|_C$, of which there are exactly $|\delta^m-1|$ by Lemma~\ref{lem:conj}.

\emph{(5)} A quasiregular map of $\Sph^n$ with empty branch set is a covering of the simply connected $\Sph^n$, hence a homeomorphism. So $\Br_f\neq\emptyset$. By (1) the compact set $\Br_f$ lies in $\Omega$, where $f^k\to q$ uniformly on compact sets. \qed

\begin{remark}
Nothing forces $d=2$: by (4), $f$ has exactly $|\delta-1|\ge d-1$ fixed points, all on $C$, of which $q$ is one. The planar analogue illustrates the configuration: if the Julia set of a Blaschke product of degree $d$ is the unit circle and both complementary discs are basins of a parabolic fixed point on the circle, then the parabolic point is a triple fixed point, and there are exactly $d-1$ fixed points, all on the circle. In $\Sph^n$, $n\ge3$, the complement of a circle is connected, which is what makes (3) possible.
\end{remark}

\section{Expansion and repelling periodic points}\label{sec:rep}

In this section $f$ is as in Theorem~\ref{thm:A} and $q$ is the parabolic fixed point. Put
\[
\PC=\bigcup_{k\ge1}f^k(\Br_f),\qquad \overline{\PC}=\PC\cup\{q\},
\]
the second equality by Theorem~\ref{thm:A}(5). Note that $\overline{\PC}\cap C=\{q\}$, and that $\Br_{f^k}=\bigcup_{j=0}^{k-1}f^{-j}(\Br_f)$, so $f^k(\Br_{f^k})=\bigcup_{i=1}^kf^i(\Br_f)\subset\PC$.

\begin{proposition}\label{prop:contract}
Let $W$ be an open chordal ball with $\overline W\cap\overline{\PC}=\emptyset$ and $W\cap C\ne\emptyset$, and let $K$ bound the dilatations of the iterates of $f$.
\begin{enumerate}
\item[\textup{(a)}] For every $k\ge1$, $f^{-k}(W)$ is the disjoint union of $d^k$ open sets each mapped homeomorphically onto $W$ by $f^k$. We call the inverses of these homeomorphisms the branches of $f^{-k}$ on $W$. They are $K$-quasiconformal.
\item[\textup{(b)}] For every ball $W'$ with $\overline{W'}\subset W$,
\[
\sup\{\diam g(W'):\ g\text{ a branch of }f^{-k}\text{ on }W\}\ \to\ 0\qquad(k\to\infty).
\]
\end{enumerate}
\end{proposition}

\begin{proof}
(a) Since $W\cap f^k(\Br_{f^k})\subset W\cap\PC=\emptyset$, the set $f^{-k}(W)$ misses $\Br_{f^k}$, so $f^k$ is a local homeomorphism there. It is proper onto $W$, and $W$ is a ball, so $f^k\colon f^{-k}(W)\to W$ is a trivial covering, of $d^k$ sheets since every point has $d^k$ preimages. The branches are inverses of restrictions of the $K$-quasiregular map $f^k$, hence $K$-quasiconformal.

(b) Each branch $g$ of $f^{-k}$ on $W$ has $g(W)\subset f^{-k}(W)$, which misses $\Br_{f^k}\supset\Br_f$. By Theorem~\ref{thm:A}(5) and the facts on branch sets recalled in Section~\ref{sec:prelim}, $\Br_f$ is an infinite set. So the branches of all $f^{-k}$ on $W$, $k\ge1$, omit a common set of $q(n,K)+1$ points, and they form a normal family by Theorem~\ref{thm:Mi}.

Let $g_i$ be branches of $f^{-k_i}$ with $k_i\to\infty$ and $g_i\to g$ locally uniformly on $W$. Let $I$ be a component of $W\cap C$. It is an open arc, because $q\notin W$. Then $g_i(I)\subset C$ and $f^{k_i}\circ g_i=\id$ on $I$. Transporting by the conjugacy $h$ of Lemma~\ref{lem:conj}, $h\circ g_i\circ h^{-1}$ is a continuous right inverse of $E_\delta^{k_i}$ on the arc $h(I)$, hence a branch of $E_\delta^{-k_i}$ there, whose image is an arc of angular length $|\delta|^{-k_i}$ times that of $h(I)$. So $\diam g_i(I)\to0$ and $g$ is constant on $I$. As recalled in Section~\ref{sec:prelim}, $g$ is $K$-quasiconformal or constant. Being constant on a nondegenerate arc, it is constant.

Thus every locally uniform limit of branches of $f^{-k_i}$ with $k_i\to\infty$ is constant. If (b) failed, there would be $\varepsilon>0$, $k_i\to\infty$ and branches $g_i$ of $f^{-k_i}$ with $\diam g_i(W')\ge\varepsilon$. By normality a subsequence converges uniformly on $\overline{W'}$ to a constant, so $\diam g_i(W')\to0$ along it, a contradiction.
\end{proof}

\begin{proof}[Proof of Theorem~\ref{thm:rep}]
(1) Let $X\subset C\setminus\{q\}$ be compact and choose $r>0$ with $3r<\dist_\chi(X,\overline{\PC})$ and $3r$ smaller than the radius of a chordal ball which is still a topological ball. Cover $X$ by finitely many balls $B(x_j,r)$, $x_j\in X$, and put $W'_j=B(x_j,2r)$ and $W_j=B(x_j,3r)$, so that $\overline{W_j}\cap\overline{\PC}=\emptyset$. Each $B(x,r)$, $x\in X$, is contained in some $W'_j$, and a branch of $f^{-k}$ on $B(x,r)$ is the restriction of a branch on $W_j$ (the former lies in one component of $f^{-k}(W_j)$). Applying Proposition~\ref{prop:contract} to each of the finitely many pairs $(W_j,W'_j)$ gives (1).

(2) Let $p\in C\setminus\{q\}$ with $f^m(p)=p$. Choose a ball $W\ni p$ with $\overline W\cap\overline{\PC}=\emptyset$ and a ball $W'\ni p$ with $\overline{W'}\subset W$. For $j\ge1$ let $g_j$ be the branch of $f^{-mj}$ on $W$ with $g_j(p)=p$. By Proposition~\ref{prop:contract}(b), $\diam g_j(W')\to0$, so $g_j\to p$ uniformly on $\overline{W'}$. Choose $j_0$ with $g_j(\overline{W'})\subset W'$ for all $j\ge j_0$, and then a ball $N\ni p$ so small that $g_1^i$ is defined on $N$ with $g_1^i(N)\subset W'$ for $0\le i\le j_0$. This is possible since $g_1$ is continuous with $g_1(p)=p$. On the connected set $N$, $g_1^i$ and $g_i$ are two continuous right inverses of $f^{mi}$ that agree at $p$, so they agree on $N$ by uniqueness of lifts through the covering of Proposition~\ref{prop:contract}(a). This holds for $i\le j_0$. If $j>j_0$ and $g_1^{j-1}=g_{j-1}$ on $N$ with image in $W'$, then $g_1^j=g_1\circ g_{j-1}$ is defined on $N$, is a right inverse of $f^{mj}$ fixing $p$, hence equals $g_j$ on $N$, with $g_j(N)\subset g_j(\overline{W'})\subset W'$. By induction $g_1^j=g_j$ on $N$ for all $j$, so $g_1^j\to p$ uniformly on $N$, and $p$ is a repelling fixed point of $f^m$.

(3) Since $q\in\overline{C\setminus\{q\}}$, it suffices to show that every $x\in C\setminus\{q\}$ is a limit of repelling periodic points. Let $\varepsilon>0$ and choose $r$ with $0<3r<\min\{\varepsilon,\dist_\chi(x,\overline{\PC})\}$, $3r$ small enough that $B(x,3r)$ is a topological ball. Put $W=B(x,3r)$, $W'=B(x,2r)$ and let $I''$ be the component of $B(x,r)\cap C$ containing $x$, an open arc. By Lemma~\ref{lem:conj} there is $k$, which we may take as large as we please, with $f^k(I'')=C$, and by Proposition~\ref{prop:contract}(b) we may also assume that every branch $g$ of $f^{-k}$ on $W$ has $\diam g(W')<r/2$. Choose $z\in I''$ with $f^k(z)=x$ and let $g$ be the branch of $f^{-k}$ on $W$ with $g(x)=z$. Then $g(\overline{W'})\subset\overline{B(z,r/2)}\subset B(x,2r)=W'$. By Brouwer's fixed point theorem $g$ has a fixed point $p'\in W'$, so $f^k(p')=p'$. By Theorem~\ref{thm:A}(4), $p'\in C$, and $p'\ne q$ since $q\notin W$. By (2), $p'$ is repelling, and $\chi(p',x)<2r<\varepsilon$.
\end{proof}

\section{Fat linking sets: orbits approach \texorpdfstring{$q$}{q} tangentially}\label{sec:fat}

In this section and the next, $f$ is as in Theorem~\ref{thm:A}, $q$ is the parabolic fixed point, and $K$ bounds the dilatations of all iterates of $f$.

\subsection*{Outline of Sections~\ref{sec:fat} and \ref{sec:lock}}
The argument is easiest to describe when $C$ is a round circle through $\infty$, that is, a line $\ell$. Write the points of $\R^n\setminus\ell$ as $(\zeta,\vartheta)\in\Hp\times\Sph^{n-2}$ with $\zeta=z+ir$, where $z$ is the coordinate along $\ell$ and $r$ is the distance to it. Since
\[
dr^2+dz^2+r^2\,d\sigma^2=r^2\Bigl(\frac{dr^2+dz^2}{r^2}+d\sigma^2\Bigr),
\]
with $d\sigma^2$ the round metric on $\Sph^{n-2}$, the complement of $\ell$ is conformally $\Hp\times\Sph^{n-2}$ with the product of the hyperbolic and round metrics. In this picture $C$ is the boundary of $\Hp$, the parabolic point $q$ is a boundary point, and each fibre $\{\zeta\}\times\Sph^{n-2}$ is a sphere which links $C$ once and generates $H_{n-2}(\Omega)$. All fibres have the same size, however close to $C$ they are.

\emph{Why planar examples do not lift.} Let $R$ be a Blaschke-type self-map of $\Hp$ with $R(\widehat\R)=\widehat\R$, $\J(R)=\widehat\R$ and parabolic fixed point $\infty$, for example $R(\zeta)=\zeta-1/\zeta$. The rotationally symmetric suspension $F(\zeta,\vartheta)=(R(\zeta),\vartheta)$ preserves $\ell$ and its complement and has the right combinatorics. But the linear distortion of $F$ at $(\zeta,\vartheta)$ is the reciprocal of the hyperbolic derivative of $R$ at $\zeta$. By Schwarz--Pick this is at least one, it is infinite at the critical points of $R$ in $\Hp$, so that $F$ is not even quasiregular along the corresponding $(n-2)$-spheres, and the hyperbolic derivative of $R^k$ tends to zero along the parabolic approach to $\infty$, like $1/k$ for $\zeta-1/\zeta$ on $i\R_+$. So even off these spheres the iterates have unbounded distortion: $F^k$ maps a set of the form (hyperbolic disc)$\,\times\,\Sph^{n-2}$ to a thin tube, of unit size around the sphere factor and of hyperbolic size tending to zero. Winding the $\Sph^{n-2}$ factor would need hyperbolic derivative larger than one, which Schwarz--Pick forbids, and by Liouville's theorem no conformal map of $\Hp\times\Sph^{n-2}$ has degree larger than one.

\emph{Fat linking sets.} For a uqr map with Julia set $C$, Theorem~\ref{thm:A}(2) says that the image of a cycle which links $C$ once again links $C$ once. Fix a compact set $T'\subset\Omega$ near $q$ with nonempty interior which contains such a cycle, and put $V_j=f^j(T')$. Two things constrain $V_j$. It still carries the linking class, so it cannot lie in a ball contained in $\Omega$, and its diameter is at least its distance from $C$. And the iterates are uniformly quasiconformal near $q$, hence uniformly quasisymmetric, so a set that is fat in every direction stays fat in every direction. Together these give Lemma~\ref{lem:fat}: each $V_j$ has diameter comparable with its distance from $C$ and contains a ball of comparable radius. In the conformal picture $V_j$ has size about one in both factors, and the thin tubes of the suspension are excluded.

\emph{Tangential approach.} The sets $V_j$ are essentially disjoint and converge to $q$. Since each is fat, each step moves it by a definite fraction of its own size (Corollary~\ref{cor:step}). On the other hand $q$ is neutral in a uniform sense (Lemma~\ref{lem:neutral}): as long as the first $m$ iterates keep $B(q,2\rho)$ inside a fixed neighbourhood of $q$ on which $f$ is injective, nothing at distance $\rho$ from $q$ changes its distance from $q$ by more than a fixed factor under $f^m$, and this lasts for a time which tends to infinity as $\rho\to0$. Only boundedly many disjoint fat sets of size comparable with $\rho$ fit in the corresponding shell, so most $V_j$ are small compared with their distance from $q$. That is, orbits approach $q$ tangentially to $C$, at first along a set of times of full density (Theorem~\ref{thm:tang}), and along all times once the locking of the next paragraph is available (Proposition~\ref{prop:always}). In the planar model $\zeta\mapsto\zeta-1/\zeta$, by contrast, orbits come in along the imaginary axis, non-tangentially and with hyperbolic step tending to zero.

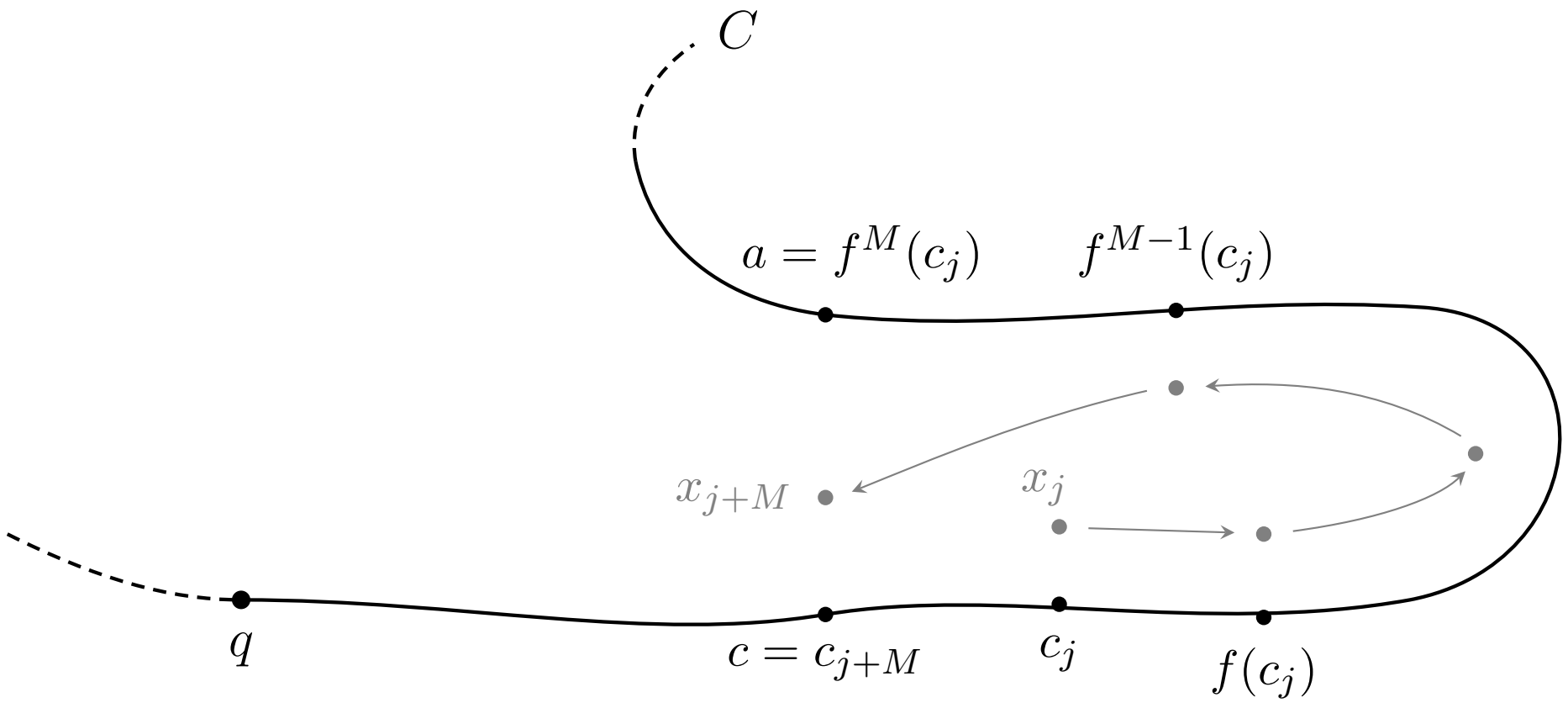
\begin{figure}[ht]
\centering
\begin{tikzpicture}[scale=1.15,>=stealth]
\draw[thick,densely dashed] (-1.6,0.45) .. controls (-1.0,0.15) and (-0.5,0.0) .. (0,0);
\draw[thick] (0,0) .. controls (1.5,0.0) and (2.8,-0.3) .. (4.0,-0.1)
   .. controls (5.2,0.1) and (6.6,-0.25) .. (8.0,0.0)
   .. controls (9.3,0.25) and (9.4,1.9) .. (8.1,2.0)
   .. controls (6.6,2.1) and (5.4,1.8) .. (4.0,1.95)
   .. controls (3.2,2.05) and (2.8,2.5) .. (2.7,3.0);
\draw[thick,densely dashed] (2.7,3.0) .. controls (2.65,3.3) and (2.8,3.6) .. (3.1,3.8);
\node at (3.4,3.9) {$C$};
\fill (0,0) circle (1.8pt);
\node[below] at (0,-0.1) {$q$};
\fill (4.0,-0.1) circle (1.5pt);
\node[below] at (4.0,-0.18) {\small$c=c_{j+M}$};
\fill (5.6,-0.03) circle (1.5pt);
\node[below] at (5.6,-0.12) {\small$c_j$};
\fill (7.0,-0.12) circle (1.5pt);
\node[below] at (7.0,-0.2) {\small$f(c_j)$};
\fill (6.4,1.98) circle (1.5pt);
\node[above] at (6.4,2.05) {\small$f^{M-1}(c_j)$};
\fill (4.0,1.95) circle (1.5pt);
\node[above] at (4.25,2.05) {\small$a=f^M(c_j)$};
\fill[gray] (5.6,0.5) circle (1.5pt);
\node[gray,above] at (5.5,0.52) {\small$x_j$};
\fill[gray] (7.0,0.45) circle (1.5pt);
\fill[gray] (8.45,1.0) circle (1.5pt);
\fill[gray] (6.4,1.45) circle (1.5pt);
\fill[gray] (4.0,0.7) circle (1.5pt);
\node[gray,left] at (3.9,0.7) {\small$x_{j+M}$};
\draw[gray,->] (5.8,0.49) -- (6.8,0.46);
\draw[gray,->] (7.2,0.47) .. controls (7.8,0.55) and (8.2,0.7) .. (8.38,0.88);
\draw[gray,->] (8.35,1.12) .. controls (7.8,1.45) and (7.2,1.5) .. (6.6,1.46);
\draw[gray,->] (6.2,1.43) .. controls (5.4,1.25) and (4.7,0.95) .. (4.18,0.74);
\end{tikzpicture}
\caption{The fold of Theorem~\ref{thm:fold}, schematically. The points $f^m(c_j)$ move away from $q$ along $C$, and the orbit of $x_j$ is locked to them by Proposition~\ref{prop:lock}. After $M$ steps the orbit is again next to a point $c=c_{j+M}$ of $C$ whose angle is no larger than that of $c_j$. So $a=f^M(c_j)$ and $c$ are within $C_3\,r(c)$ of each other in space, and at least $M$ steps apart along $C$.}\label{fig:fold}
\end{figure}

\emph{Locking and folding.} All of this also holds for a translation of $\R^n$ with an invariant line, in a chart at the fixed point $\infty$, so it does not by itself contradict anything. What distinguishes $f$ from a translation is that $q$ repels on $C$ from both sides, and this is used in Section~\ref{sec:lock}. Once $V_j$ is small compared with its distance from $q$, a single ball on which $f^m$ is quasiconformal contains both $V_j$ and the nearby points of $C$, and quasisymmetry ties them together: the orbit of a point $x_j\in V_j$ stays within a bounded number of fundamental arcs of the orbit of the nearest Julia point $c_j$ (Lemma~\ref{lem:return} and Proposition~\ref{prop:lock}). But $f|_C$ is conjugate to $z\mapsto z^\delta$, so the angle of $f^m(c_j)$ grows like $\delta^m$, while $x_{j+m}\to q$. Both can hold only if $f^M(c_j)$, which is $M$ steps out along $C$, lies next to a point of $C$ that is much nearer to $q$ along $C$. This is the fold of Theorem~\ref{thm:fold}, shown in Figure~\ref{fig:fold}, and together with the return count of Lemma~\ref{lem:return} it contradicts bounded turning near $q$ (Lemma~\ref{lem:atq}). The dynamics then carries this to every subarc of $C$.

The proofs below do not assume that $C$ is round and do not use the product structure. The linking class of Theorem~\ref{thm:A}(2) takes its place.

\subsection*{The chart}
By Theorem~\ref{thm:A}(5) the branch set is a nonempty subset of $\Omega$. We fix a stereographic chart of $\Sph^n$ in which $q=0$ and the point at infinity lies in $\Br_f$. Thus $C$ is a compact subset of $\R^n$. In this section and the next, $|x-y|$, $B(x,r)$, $\diam$ and $\dist$ refer to the Euclidean metric of this chart, and $B(r)=B(0,r)$. Stereographic projection is conformal, so dilatations and moduli of path families are unchanged. Every Euclidean ball of the chart is a chordal ball, so Proposition~\ref{prop:contract} applies to Euclidean balls whose closures miss $\overline{\PC}$. It is bi-Lipschitz on compact subsets of $\R^n$, so $C$ is of bounded turning in the chordal metric if and only if it is in the Euclidean metric of the chart. We write $\eta=\eta_{n,K}$ for the function in \eqref{eq:qs}, and $H=\eta(1)$.

\subsection*{The angular coordinate and the neighbourhood \texorpdfstring{$U$}{U}}
By Lemma~\ref{lem:conj} there is a homeomorphism $h\colon C\to\Sph^1$ with $h\circ f=E_\delta\circ h$ on $C$. The point $\xi=h(q)$ is fixed by $E_\delta$, so $\xi^{\delta-1}=1$, and then $\xi^{-1}h$ is again a conjugacy. So we may assume $h(q)=1$. Fix $\theta_1\in(0,\pi/|\delta|)$, let
\[
\Sigma=h^{-1}\bigl(\{e^{it}:|t|<\theta_1\}\bigr),
\]
an open subarc of $C$ containing $q$, and let $\theta\colon\Sigma\to(-\theta_1,\theta_1)$ be the homeomorphism with $h(c)=e^{i\theta(c)}$. Since $|\delta|\theta_1<\pi$, for $c\in\Sigma$ we have
\begin{equation}\label{eq:theta}
f(c)\in\Sigma\iff|\delta\,\theta(c)|<\theta_1,\qquad\text{and then}\quad\theta(f(c))=\delta\,\theta(c).
\end{equation}
Fix $r_U>0$ so small that $f$ is injective on $U=B(r_U)$, the image $f(U)$ is a bounded subset of $\R^n$, and $C\cap(U\cup f(U))\subset\Sigma$. Since $\Sigma\ne C$, the circle $C$ is not contained in $U$, so $\diam C\ge r_U$. For $c\in C\cap U$, $c\ne q$, put
\[
r(c)=|f(c)-c|,
\]
the size of the ``fundamental arc'' of $C$ at $c$. By \eqref{eq:theta}, $r(c)>0$. For $0<\rho<r_U/2$ let
\[
m^*(\rho)=\sup\{m\ge1:\ f^i(B(2\rho))\subset U\ \text{for }0\le i<m\}.
\]
This is finite: a point $c\in C\cap B(2\rho)$, $c\ne q$, cannot have its whole forward orbit in $U$, because by \eqref{eq:theta} the numbers $\delta^i\theta(c)$ would all lie in $(-\theta_1,\theta_1)$.

\subsection{The neutral point}

\begin{lemma}\label{lem:neutral}
Let $0<\rho<r_U/2$ and $1\le m\le m^*(\rho)$. Then $f^m$ is injective on $B(2\rho)$ and
\[
\rho/H\le|f^m(x)|\le H\rho\qquad\text{whenever }|x|=\rho .
\]
In particular $|x|/H\le|f(x)|\le H|x|$ for $|x|<r_U/2$, and $m^*(\rho)\to\infty$ as $\rho\to0$.
\end{lemma}

\begin{proof}
Since $f^i(B(2\rho))\subset U$ for $i<m$ and $f|_U$ is injective, $f^m$ is injective on $B(2\rho)$, and its image lies in the bounded set $f(U)$. So $f^m$ is a $K$-quasiconformal embedding of $B(2\rho)$ into $\R^n$, and \eqref{eq:round} applies with $x=q$, $s=\rho$: $B(\ell)\subset f^m(B(\rho))\subset\overline B(\ell^+)$ with $\ell^+\le H\ell$.

Suppose $\ell>\rho$. Then $\psi=(f^m|_{B(\rho)})^{-1}$ maps $B(\ell)$ into $B(\rho)$, and all its iterates are $K$-quasiconformal. The rings $\psi^k(B(\ell)\setminus\overline B(\rho))$, $k\ge0$, are disjoint, each separates $q$ from $\partial B(\ell)$, and by quasi-invariance the moduli of the families of paths joining their boundary components are bounded above. Every path which joins the continuum $E=\bigcap_k\psi^k(B(\ell))$ to $\partial B(\ell)$ crosses all these rings, so by the serial rule for moduli \cite[\S6]{Va} the family of such paths has modulus zero. By \eqref{eq:loewner}, $E$ is a single point, which is $q$. Since $\psi^k(B(\ell))\subset\psi^{k-1}(\overline B(\rho))$, it follows that $\psi^k\to q$ uniformly on $B(\ell)$. Take $x\in\Omega$. Then $y_k=f^{mk}(x)\to q$, so $y_k\in B(\rho)$ for $k\ge k_0$, and $\psi(y_{k+1})=y_k$ for such $k$, because $y_k$ is a preimage of $y_{k+1}$ under $f^m$ in $B(\rho)$. Thus $y_k=\psi^i(y_{k+i})$ for all $i\ge0$. Letting $i\to\infty$ gives $y_k=q$, which is impossible because $q\in C$. Hence $\ell\le\rho$ and $\ell^+\le H\rho$.

Suppose $\ell^+<\rho$. Then $f^m$ maps $\overline B(\rho)$ into $B(\rho)$, the iterates $f^{mk}$ are injective on $B(\rho)$, and the same argument, applied to the rings $f^{mk}(B(\rho)\setminus\overline B(\ell^+))$, shows that $f^{mk}\to q$ uniformly on $B(\rho)$. But $B(\rho)$ contains uncountably many points of $C$, and only countably many points of $C$ have orbits converging to $q$, because $f|_C$ is conjugate to $E_\delta$, and an orbit of $E_\delta$ which converges to the fixed point $1$ is eventually equal to $1$. Hence $\ell^+\ge\rho$ and $\ell\ge\rho/H$.

The case $m=1$ gives the bounds for $f$, and then $f^i(B(2\rho))\subset B(2H^i\rho)$ as long as $2H^i\rho<r_U/2$, which shows that $m^*(\rho)\to\infty$ as $\rho\to0$.
\end{proof}

So $q$ is neutral in a uniform sense: as long as $m\le m^*(\rho)$, nothing at distance $\rho$ from $q$ has moved towards or away from $q$ by more than the factor $H$. In the planar model $w\mapsto w+w^3$ this window has length about $\rho^{-2}/8$.

\subsection{Fat linking sets}

\begin{lemma}\label{lem:fat}
There are a compact connected set $T'\subset\Omega\cap B(r_U/2)$ with nonempty interior, a point $x'$ in its interior, an open set $G$ with $T'\subset G\subset B(r_U/2)$ and $f(G)\subset G$, and constants $A_0,C_0\ge1$, $c_1\in(0,1)$, $J_0\in\N$, such that the sets $V_j=f^j(T')$, the points $x_j=f^j(x')$ and the numbers $d_j=\diam V_j$ have the following properties for all $j\ge0$.
\begin{enumerate}[label=\textup{(\alph*)}]
\item $f^j|_G$ is a $K$-quasiconformal embedding, $V_j\subset G$, and $V_j\to q$.
\item $\dist(x,C)\le d_j\le A_0\,\dist(V_j,C)$ for every $x\in V_j$. In particular $d_j\le A_0|x_j|$.
\item $B(x_j,c_1d_j)\subset V_j$.
\item $V_j\cap V_{j+l}=\emptyset$ for $l\ge J_0$. Hence no point lies in more than $J_0$ of the sets $V_j$.
\item $C_0^{-1}d_j\le d_{j+1}\le C_0d_j$.
\item $c_1d_j\le|x_{j+1}-x_j|\le C_0d_j$.
\end{enumerate}
Moreover, given any compact set $X\subset\Omega$ and $x\in X$, the construction can be made so that $f^{k_0}(X)\subset T'$ and $x'=f^{k_0}(x)$ for some $k_0$.
\end{lemma}

Here $d_j$ should not be confused with the degree $d$ of $f$, which does not appear in this section or the next.

\begin{proof}
Let $T_0\subset\Omega$ be a compact connected polyhedron with $X$ in its interior which contains the support of a cycle representing a generator of $H_{n-2}(\Omega)$. Let $T=T_0\cup f(T_0)\cup\beta$ with $\beta$ a path in $\Omega$ from $T_0$ to $f(T_0)$, and let $T^+\subset\Omega$ be a compact neighbourhood of $T$. Fix $r_1<r_U/2$. By Theorem~\ref{thm:A}(3) there is $k_0$ with $f^k(T^+)\subset B(r_1)$ for all $k\ge k_0$. Put
\[
G=\text{interior of }\{y\in B(r_1):\ f^i(y)\in B(r_1)\ \text{for all }i\ge0\},\qquad T'=f^{k_0}(T),\quad x'=f^{k_0}(x).
\]
Then $f(G)\subset G$ because $f$ is open, $T'\subset f^{k_0}(\operatorname{int}T^+)\subset G$, and $f^j$ is injective on $G$ because $f^i(G)\subset U$ for all $i$. This is (a). Also $x'$ is an interior point of $T'$, again because $f$ is open, and $T'\cap f(T')\supset f^{k_0+1}(T_0)\ne\emptyset$, so $T''=T'\cup f(T')$ is compact, connected and contained in $G$.

\emph{(b), first inequality.} By Theorem~\ref{thm:A}(2), $V_j$ contains the support of a cycle whose class in $H_{n-2}(\Omega)$ is $\pm$ a generator. If $x\in V_j$ and $\dist(x,C)>d_j$, then $V_j$ lies in the ball $B(x,\dist(x,C))\subset\Omega$, in which every $(n-2)$-cycle bounds, a contradiction.

\emph{(b), second inequality.} Let $\Gamma_j$ be the family of paths in $\R^n$ joining $V_j$ to $C$. A path $\gamma\in\Gamma_j$ starts at $f^j(y)$ for some $y\in T'$, and its $f^j$-lift starting at $y$ is defined on the whole parameter interval and ends in $f^{-j}(C)=C$. Unless $\gamma$ passes through the point $f^j(\infty)$, this lift is a path in $\R^n$, and so belongs to $\Gamma_0$. Thus every path in $\Gamma_j$ which does not pass through $f^j(\infty)$ is the image under $f^j$ of a path in $\Gamma_0$. Paths through a given point form a family of modulus zero, so Poletsky's inequality, applied to the paths in $\Gamma_0$ which arise in this way, gives $M(\Gamma_j)\le K\,M(\Gamma_0)$, and $M(\Gamma_0)<\infty$ because $\dist(T',C)>0$. Since $V_j$ and $C$ are continua, \eqref{eq:loewner} gives
\[
\phi_n\bigl(\dist(V_j,C)/\min\{d_j,\diam C\}\bigr)\le K\,M(\Gamma_0).
\]
Here $d_j\le2r_1<r_U\le\diam C$, so the minimum is $d_j$, and since $\phi_n$ is decreasing with $\phi_n(t)\to\infty$ as $t\to0$, this gives $d_j\le A_0\,\dist(V_j,C)$ with $A_0$ independent of $j$. Finally $\dist(V_j,C)\le|x_j-q|$.

\emph{(c), (e) and (f).} The point $x'$ is not fixed by $f$, by Theorem~\ref{thm:A}(4). Choose $r_0>0$ with $r_0\le|f(x')-x'|$, $B(z,6r_0)\subset G$ for all $z\in T''$, $B(x',r_0)\subset T'$ and $B(f(x'),r_0)\subset f(T')$, and cover $T''$ by balls $B(z_i,r_0)$, $1\le i\le N$, with $z_i\in T''$, $z_1=x'$, $z_2=f(x')$. Let $\varphi=f^j$. If two of the balls meet, then $B(z_{i'},r_0)\subset B(z_i,3r_0)$, and \eqref{eq:qs} on $\overline B(z_i,3r_0)$ gives $\diam\varphi(B(z_{i'},r_0))\le2\eta(3)\diam\varphi(B(z_i,r_0))$. As $T''$ is connected, the diameters of the sets $\varphi(B(z_i,r_0))$ are pairwise comparable with constant $C_1=(2\eta(3))^N$, and $\diam\varphi(T'')\le NC_1\diam\varphi(B(z_i,r_0))$ for each $i$. Both $V_j=\varphi(T')$ and $V_{j+1}=\varphi(f(T'))$ contain one of these sets and lie in $\varphi(T'')$. This is (e) with $C_0=NC_1$. By \eqref{eq:round}, $\varphi(B(x',r_0))$ contains the ball about $x_j$ of radius $\diam\varphi(B(x',r_0))/2H\ge d_j/(2HNC_1)$. This is (c), with $c_1=1/(2HNC_1)$. Finally $f(x')\in G\setminus B(x',r_0)$ and $\varphi$ is injective on $G$, so $x_{j+1}=\varphi(f(x'))$ does not lie in $\varphi(B(x',r_0))\supset B(x_j,c_1d_j)$. Also $x_j$ and $x_{j+1}$ lie in $\varphi(T'')$, whose diameter is at most $NC_1\diam\varphi(B(x',r_0))\le C_0d_j$. This is (f).

\emph{(d).} Since $V_l\to q\notin T'$, the number $J_0=1+\max\{l:T'\cap V_l\ne\emptyset\}$ is finite. If $y\in V_j\cap V_{j+l}$, then $y=f^j(a)=f^j(b)$ with $a\in T'$, $b\in V_l$, both in $G$, so $a=b$ and $l<J_0$.
\end{proof}

The content of (b) and (c) is that the images of the fixed set $T'$ keep their shape: each $V_j$ is a ``fat'' set which wraps around $C$ and whose diameter is comparable with its distance from $C$. Uniform quasiregularity enters through the uniform quasisymmetry of the embeddings $f^j|_G$ and through Poletsky's inequality. The dimension enters through the linking class. For the suspension described in the outline above the sets $V_j$ are thin tubes around $(n-2)$-spheres (thin tori when $n=3$), and (c) fails. In the planar models there is no linking class of positive dimension, and the first inequality of (b) fails for a connected set $T'$. Note also that the first inequality in (b) uses only that $f^j_*$ does not kill the generator of $H_{n-2}(\Omega)$.

\subsection{No non-tangential approach}

\begin{theorem}\label{thm:tang}
For $0<\varepsilon\le1$ let $N_1(\varepsilon)$ be the integer part of $J_0\bigl((1+A_0)H^2/(c_1\varepsilon)\bigr)^n$. For every $j\ge0$,
\[
\#\bigl\{m:\ 0\le m\le m^*(|x_j|),\ d_{j+m}\ge\varepsilon|x_{j+m}|\bigr\}\ \le\ N_1(\varepsilon).
\]
Consequently, for every $x\in\Omega$ and every $\varepsilon>0$, the set of $k$ with $\dist(f^k(x),C)\ge\varepsilon|f^k(x)|$ has density zero.
\end{theorem}

\begin{proof}
Put $\rho=|x_j|<r_U/2$ and let $0\le m\le m^*(\rho)$. By Lemma~\ref{lem:neutral}, $\rho/H\le|x_{j+m}|\le H\rho$. By Lemma~\ref{lem:fat}(b), $V_{j+m}\subset\overline B((1+A_0)|x_{j+m}|)\subset\overline B((1+A_0)H\rho)$. If $d_{j+m}\ge\varepsilon|x_{j+m}|$, then by (c) the set $V_{j+m}$ contains a ball of radius $c_1\varepsilon\rho/H$. By (d) these balls have multiplicity at most $J_0$ in $\overline B((1+A_0)H\rho)$, which gives the bound. For the last statement, apply Lemma~\ref{lem:fat} with $X=\{x\}$: then $\dist(x_k,C)\le d_k$ by (b), consecutive windows $[j,j+m^*(|x_j|)]$ have length tending to infinity, and each contains at most $N_1(\varepsilon)$ exceptional indices.
\end{proof}

\begin{corollary}[positive step]\label{cor:step}
For all $j\ge0$,
\[
|x_{j+1}-x_j|\ \ge\ c_1d_j\ \ge\ c_1\dist(x_j,C).
\]
Hence, if $k_D$ denotes the quasihyperbolic metric of $D=\R^n\setminus C$, then $k_D(x_j,x_{j+1})\ge\log(1+c_1)$ for all $j\ge0$.
\end{corollary}

\begin{proof}
This is the first inequality of Lemma~\ref{lem:fat}(f) and Lemma~\ref{lem:fat}(b), together with \eqref{eq:GP}.
\end{proof}

\section{Locking to the Julia set, and folding}\label{sec:lock}

In this section we assume that $\delta\ge2$. This is no loss for Theorem~\ref{thm:main}: replacing $f$ by $f^2$ changes neither $C$ nor $q$ nor $\Omega$, and replaces $\delta$ by $\delta^2\ge4$. The chart fixed for $f$ serves for $f^2$, because $\Br_f\subset\Br_{f^2}$. The chart, the angular coordinate $\theta$ on $\Sigma$, the neighbourhood $U$, the function $r(c)=|f(c)-c|$ and the numbers $m^*(\rho)$ are those of Section~\ref{sec:fat}, and $T'$, $G$, $V_j$, $x_j$, $d_j$ and the constants $A_0,C_0,c_1,J_0$ are those of Lemma~\ref{lem:fat}, for a compact set $X\subset\Omega$. Any fixed choice of $X$ will do, for instance a single point, except where a particular $X$ is named. For each $j$ let $c_j\in C$ be a point with $|x_j-c_j|=\dist(x_j,C)$. If there are several such points, $c_j$ may be any of them, and no constant below depends on the choice. By Lemma~\ref{lem:fat}(b), $|x_j-c_j|\le d_j$. Also $c_j\to q$, so $c_j\in\Sigma$ for all large $j$, and $\theta(c_j)\to0$. Since $\diam V_j=d_j$ there is $y_j\in V_j$ with $|y_j-x_j|\ge d_j/2$.

\subsection*{Constants}
The constants of this section are fixed in the following order. The function $\eta$ and $H=\eta(1)$ depend only on $n$ and $K$. The constants $A_0$, $C_0$, $c_1$ and $J_0$ of Lemma~\ref{lem:fat} and the numbers $N_1(\varepsilon)$ of Theorem~\ref{thm:tang} depend also on $f$ and on the compact set $X$. So do the constants introduced below, with two exceptions. The radii $\rho_P$, chosen in Section~\ref{ss:iter}, and the constants $c'$ and $\rho_1$ depend only on $f$ and the chart. Lemma~\ref{lem:return} introduces $\kappa_1=\eta(2)$ and, for each $\omega\ge1$, the constants $\kappa_2$, $\kappa$, $\lambda$, $\kappa'$, $\mu$, $\varepsilon_\omega$ and $N_2(\omega)$, and of these $\kappa_1$, $\kappa_2$, $\kappa$, $\lambda$ and $\varepsilon_\omega$ depend only on $n$, $K$ and $\omega$. We write $\varepsilon_0$ for $\varepsilon_\omega$ with $\omega=1$. Proposition~\ref{prop:fund} introduces $C_2$ and $j_1$, Lemma~\ref{lem:sep} introduces $c'$ and $\rho_1$, Proposition~\ref{prop:always} introduces $\rho_2$ and $j_2$, and $C_3=(1+\kappa_1)C_2$ appears in Theorem~\ref{thm:fold}.

\subsection{Iterates near \texorpdfstring{$q$}{q}}\label{ss:iter}
For each $P\ge1$ choose $\rho_P>0$ with $2H^{P}\rho_P<r_U/2$, so small that $B(2\rho_P)\setminus\{q\}$ contains no fixed point of $f^p$ for $1\le p\le P$. This is possible because, by Theorem~\ref{thm:A}(4), each $f^p$ has finitely many fixed points. Then for $0\le p\le P$:
\begin{enumerate}[label=\textup{(F\arabic*)}]
\item $f^p$ is a $K$-quasiconformal embedding of $B(2\rho_P)$ into $U$.
\item $\theta(f^p(c))=\delta^p\theta(c)$ for $c\in C\cap B(2\rho_P)$.
\item if $p\ne0$, then $f^p$ has no fixed point in $B(2\rho_P)\setminus\{q\}$.
\end{enumerate}
Here (F1) follows from Lemma~\ref{lem:neutral}, which gives $f^i(B(2\rho_P))\subset B(2H^i\rho_P)\subset U$ for $i\le P$. Then (F2) follows from \eqref{eq:theta}, and (F3) from the choice of $\rho_P$.

\subsection{A return count}

\begin{lemma}\label{lem:return}
Let $\omega\ge1$. There are $\varepsilon_\omega\in(0,\tfrac1{18}]$, $\lambda\ge2\omega$, $\mu>1$ and $N_2=N_2(\omega)\in\N$, depending only on $\omega$, $n$, $K$ and the constants of Lemma~\ref{lem:fat}, with the following property. Let $P\ge1$ and let $j\ge0$ satisfy $|x_j|<\rho_P$ and $d_j\le\varepsilon_\omega|x_j|$. Put $\cA=C\cap B(c_j,\omega d_j)$ and
\[
\mathcal R=\{p:\ 0\le p\le P,\ f^p(\cA)\cap B(c_j,\omega d_j)\ne\emptyset\}.
\]
Then $\#\mathcal R\le N_2$, and $d_j/\mu<d_{j+p}<\lambda d_j$ for every $p\in\mathcal R$. Moreover, for every $0\le p\le P$,
\begin{equation}\label{eq:anchor}
|f^p(c_j)-x_{j+p}|\le\kappa_1d_{j+p},\qquad \kappa_1:=\eta(2).
\end{equation}
\end{lemma}

\begin{figure}[ht]
\centering
\begin{tikzpicture}[scale=1.15,>=stealth]
\draw[gray] (0,0) circle (1.7);
\draw[gray] (0,0) circle (3.3);
\node[gray] at (1.75,-1.05) {\small$B_\omega$};
\node[gray] at (3.05,-2.0) {\small$B_\lambda$};
\draw[thick] (-5.4,-0.9) .. controls (-3.6,0.7) and (-1.4,-0.6) .. (0,0) .. controls (1.4,0.6) and (3.4,-0.7) .. (5.4,0.4);
\node at (5.6,0.4) {$C$};
\fill (0,0) circle (1.6pt);
\node[below] at (0.05,-0.05) {\small$c_j$};
\draw[fill=gray!30] (0.35,0.95) ellipse (0.5 and 0.38);
\fill (0.35,0.95) circle (1.2pt);
\node[right] at (0.85,1.0) {\small$V_j\ni x_j$};
\draw[fill=gray!30] (-2.0,1.25) ellipse (0.72 and 0.55);
\fill (-2.0,1.25) circle (1.2pt);
\node[above] at (-2.6,1.8) {\small$V_{j+p}\ni x_{j+p}$};
\draw[->] (-0.1,1.22) .. controls (-0.5,1.6) and (-0.9,1.6) .. (-1.3,1.45);
\node at (-0.6,1.8) {\small$f^p$};
\fill (0.907,0.166) circle (1.4pt);
\node[below] at (1.0,0.12) {\small$c^*$};
\fill (-0.926,-0.170) circle (1.4pt);
\node[below] at (-0.95,-0.22) {\small$f^p(c^*)$};
\fill (-1.987,-0.115) circle (1.4pt);
\node[below] at (-2.2,-0.17) {\small$f^p(c_j)$};
\draw[densely dotted] (-1.987,-0.115) -- (-2.0,1.25);
\end{tikzpicture}
\caption{The configuration of Lemma~\ref{lem:return}. The balls $B_\omega$ and $B_\lambda$ are centred at $c_j$ and have radii $\omega d_j$ and $\lambda d_j$. An index $p$ belongs to $\mathcal R$ when $f^p$ maps some point $c^*$ of $\cA=C\cap B_\omega$ back into $B_\omega$. Then $V_{j+p}$ has diameter comparable with $d_j$ and lies within a bounded multiple of $d_j$ of $c_j$. The dotted segment has length at most $\kappa_1d_{j+p}$, by \eqref{eq:anchor}.}\label{fig:return}
\end{figure}
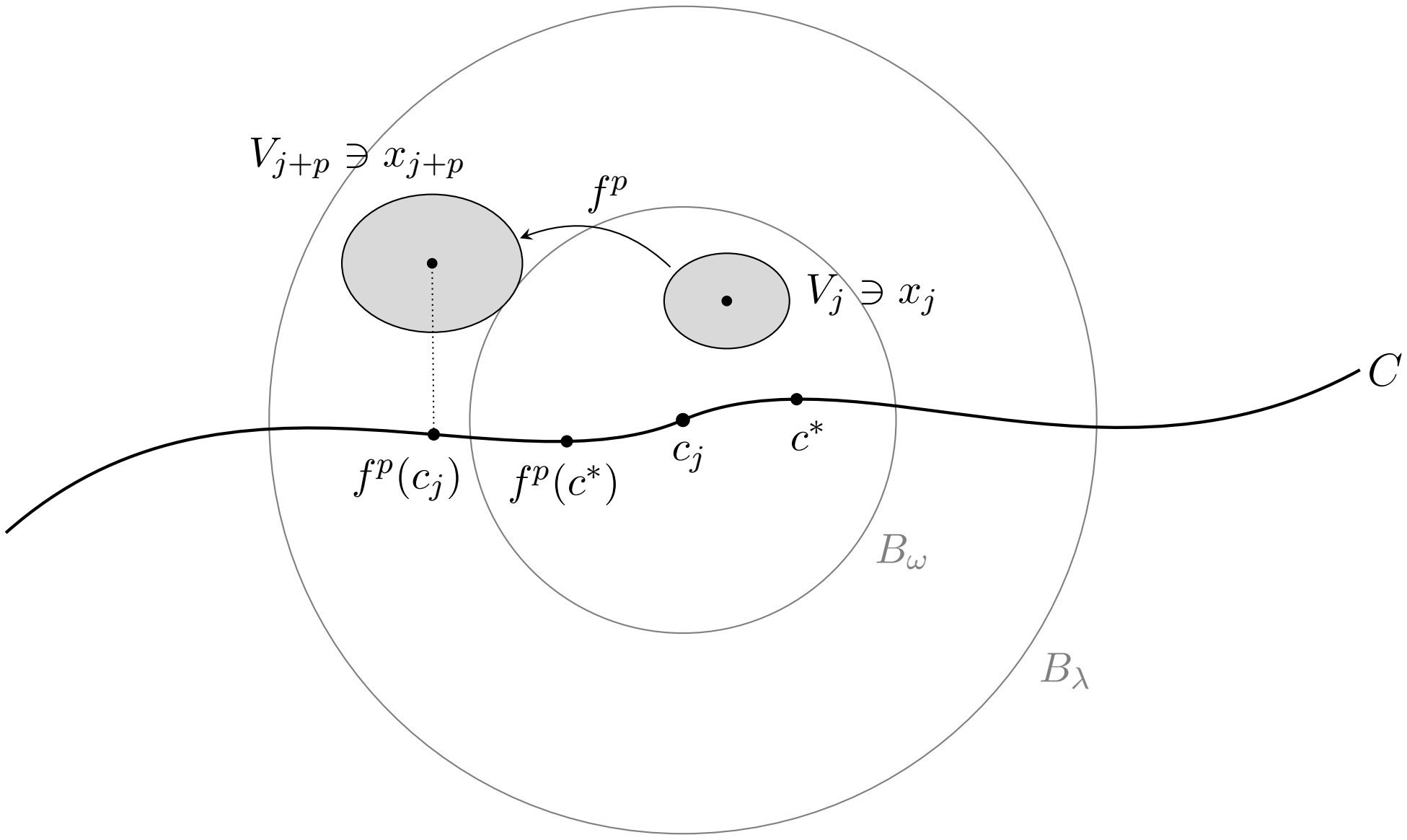

The configuration is shown in Figure~\ref{fig:return}.

\begin{proof}
Put $\kappa_2=\eta(2\omega+2)$, $\kappa=\kappa_1+\kappa_2$, choose $\lambda\ge\max\{2\omega,4\}$ with $2\eta(2/\lambda)(\kappa+2)\le1$, and put $\kappa'=\kappa+\eta(\lambda A_0)(1+\kappa_1)$, $\mu=1+\kappa'$, $\varepsilon_\omega=1/(4\lambda+2)$. Write $B_s=B(c_j,sd_j)$. Since $|c_j|\le|x_j|+d_j$ and $(2\lambda+1)d_j\le|x_j|/2$, we have $B_{2\lambda}\subset B(2|x_j|)\subset B(2\rho_P)$. Since $|c_j|\ge|x_j|-d_j>2\lambda d_j$, we have $q\notin B_{2\lambda}$. Fix $p$ with $0\le p\le P$ and put $F=f^p$. By (F1), \eqref{eq:qs} holds for $F$ on $\overline B_\lambda$. Recall that $V_j\subset\overline B_2$, that $|y-c_j|\ge d_j/A_0$ for all $y\in V_j$, and that $F(V_j)=V_{j+p}$.

\emph{Step 1.} Taking $(a,b,c)=(x_j,c_j,y_j)$ in \eqref{eq:qs} gives $|F(c_j)-F(x_j)|\le\eta(2)|F(y_j)-F(x_j)|\le\kappa_1d_{j+p}$, which is \eqref{eq:anchor}. Taking $(a,b,c)=(x_j,c^*,y_j)$ with $c^*\in\cA$ gives $|F(c^*)-x_{j+p}|\le\kappa_2d_{j+p}$. So if $p\in\mathcal R$, witnessed by $c^*\in\cA$ with $F(c^*)\in B_\omega$, then
\begin{equation}\label{eq:centre}
|F(c_j)-c_j|\le\kappa\,d_{j+p}+\omega d_j,\qquad |x_{j+p}-c_j|\le\kappa_2d_{j+p}+\omega d_j .
\end{equation}

For $p=0$ the bounds $d_j/\mu<d_{j+p}<\lambda d_j$ are trivial, since $\lambda,\mu>1$.

\emph{Step 2: $d_{j+p}<\lambda d_j$ for $p\in\mathcal R\setminus\{0\}$.} For $|w-c_j|=\lambda d_j$ and $y\in V_j$, \eqref{eq:qs} with $(a,b,c)=(c_j,y,w)$ gives $|F(y)-F(c_j)|\le\eta(2/\lambda)|F(w)-F(c_j)|$. Some $y\in V_j$ has $|F(y)-F(c_j)|\ge d_{j+p}/2$, so by \eqref{eq:round} and the choice of $\lambda$, $F(B_\lambda)\supset B(F(c_j),(\kappa+2)d_{j+p})$, and by \eqref{eq:centre} this contains $B(c_j,2d_{j+p}-\omega d_j)$. If $d_{j+p}\ge\lambda d_j$, then $2d_{j+p}-\omega d_j>\lambda d_j$, because $\omega\le\lambda/2$, so $F(B_\lambda)\supset\overline B_\lambda$, and $(F|_{B_\lambda})^{-1}$ maps $\overline B_\lambda$ continuously into $B_\lambda$. By Brouwer's theorem it has a fixed point in $B_\lambda$, which is a fixed point of $f^p$ in $B(2\rho_P)\setminus\{q\}$, contradicting (F3).

\emph{Step 3: $d_{j+p}>d_j/\mu$ for $p\in\mathcal R\setminus\{0\}$.} For $|w-c_j|\le\lambda d_j$ and $y\in V_j$, \eqref{eq:qs} with $(a,b,c)=(c_j,w,y)$ and \eqref{eq:anchor} give $|F(w)-F(c_j)|\le\eta(\lambda A_0)|F(y)-F(c_j)|\le\eta(\lambda A_0)(1+\kappa_1)d_{j+p}$. With \eqref{eq:centre}, $F(\overline B_\lambda)\subset\overline B(c_j,\kappa'd_{j+p}+\omega d_j)$. If $d_{j+p}\le d_j/\mu$, the radius of this ball is less than $(1+\omega)d_j\le\lambda d_j$, because $\lambda\ge\max\{2\omega,4\}\ge1+\omega$, so $F$ maps $\overline B_\lambda$ into $B_\lambda$, and Brouwer's theorem gives a fixed point of $f^p$ in $B_\lambda$, again contradicting (F3).

\emph{Step 4: counting.} For $p\in\mathcal R$, by \eqref{eq:centre} and Steps 2 and 3, $V_{j+p}\subset B\bigl(c_j,(\omega+(1+\kappa_2)\lambda)d_j\bigr)$, and by Lemma~\ref{lem:fat}(c) it contains a ball of radius $c_1d_j/\mu$. By Lemma~\ref{lem:fat}(d), $\#\mathcal R$ is at most the integer part $N_2$ of $J_0\bigl((\omega+(1+\kappa_2)\lambda)\mu/c_1\bigr)^n$.
\end{proof}

Note that $N_2$ does not depend on $P$. This is used twice below, where $P$ is chosen larger than $N_2$.

\subsection{The fundamental scale}

\begin{proposition}\label{prop:fund}
Let $\varepsilon_0$ be the constant $\varepsilon_\omega$ of Lemma~\ref{lem:return} for $\omega=1$. There are $C_2$ and $j_1$ such that $d_j\le C_2\,r(c_j)$ for every $j\ge j_1$ with $d_j\le\varepsilon_0|x_j|$.
\end{proposition}

\begin{proof}
Apply Lemma~\ref{lem:return} with $\omega=1$ and $P=N_2+1$, for $j$ so large that its hypotheses hold. Suppose $M_0:=d_j/r(c_j)>1$, so that $f(c_j)\in B_1$. If $f^i(c_j)\in B_1$ for all $0\le i\le P$, then $\{0,\dots,P\}\subset\mathcal R$, which is impossible. So there is a least $p_0\le P$ with $|f^{p_0}(c_j)-c_j|\ge d_j$. Then $\{0,\dots,p_0-1\}\subset\mathcal R$, hence $p_0\le N_2$ and $d_{j+i}<\lambda d_j$ for $i<p_0$. For such $i$, \eqref{eq:qs} for $f^i$ with $(a,b,c)=(c_j,f(c_j),y)$, $y\in V_j$, and \eqref{eq:anchor} give
\[
|f^{i+1}(c_j)-f^i(c_j)|\le\eta(A_0/M_0)\,|f^i(y)-f^i(c_j)|\le\eta(A_0/M_0)(1+\kappa_1)\lambda d_j .
\]
Summing over $i<p_0$, $d_j\le N_2\,\eta(A_0/M_0)(1+\kappa_1)\lambda d_j$, which bounds $M_0$ by a constant $C_2$.
\end{proof}

In words: the sets $V_j$ have to move by a definite fraction of their own size at every step, they are tied by quasisymmetry to the Julia points inside the ball $B(c_j,\lambda d_j)$, and so those Julia points must move by a comparable amount in one step.

\begin{lemma}[separation]\label{lem:sep}
There are $c'>0$ and $\rho_1>0$ such that if $c\in C$, $0<|c|<\rho_1$, $c''\in C$ and $|c''-c|<c'r(c)$, then $c''\in\Sigma$ and $\delta^{-1/2}<\theta(c'')/\theta(c)<\delta^{1/2}$.
\end{lemma}

\begin{proof}
Fix $\theta^*>0$ with $\delta^2\theta^*<\theta_1$, and the compact set $I^*=\{c\in\Sigma:\theta^*\le|\theta(c)|\le\delta^2\theta^*\}$. Put $\varrho_0=\dist(I^*,\overline{\PC})/8$, where $\PC$ is the forward orbit of the branch set, as in Section~\ref{sec:rep}. Here $\varrho_0>0$ because $\overline{\PC}\cap C=\{q\}$. By uniform continuity of $\theta$ and of its inverse we can choose, in this order: $\varepsilon_\theta\in(0,\theta^*(1-\delta^{-1/2}))$ such that every subarc of $\Sigma$ of angular length less than $\varepsilon_\theta$ which meets $I^*$ has diameter less than $\varrho_0$; then $\varrho\in(0,\varrho_0/8]$ such that $|w-z|<4\varrho$, $z\in I^*$, $w\in C$ imply $w\in\Sigma$ and $|\theta(w)-\theta(z)|<\varepsilon_\theta$; then $\varepsilon_\theta'\in(0,\varepsilon_\theta]$ such that every subarc of $\Sigma$ of angular length less than $\varepsilon_\theta'$ which meets $I^*$ has diameter less than $\varrho$.

Choose $\rho_1>0$ so small that $C\cap B(\rho_1)\subset U\cap\Sigma$ and $|\theta|<\theta^*$ on $C\cap B(\rho_1)$. Let $c\in C$ with $0<|c|<\rho_1$. Then $r(c)$ is defined. Suppose first that $\theta(c)>0$. Let $\tau\ge1$ be the integer with $\delta^\tau\theta(c)\in[\theta^*,\delta\theta^*)$. By \eqref{eq:theta}, $\tilde c=f^\tau(c)$ lies in $\Sigma$ and $\theta(\tilde c)=\delta^\tau\theta(c)$. For $z\in I^*$ with $\theta(z)>0$ let $g_z$ be the branch of $f^{-\tau}$ on $B(z,\varrho_0)$ which maps $z$ to the point of $\Sigma$ with angle $\delta^{-\tau}\theta(z)$ (Proposition~\ref{prop:contract}). It is $K$-quasiconformal, and its image lies in $\R^n$, because $f^\tau(\infty)\in\PC\cup\{\infty\}$ does not lie in $B(z,\varrho_0)$. This is where the normalisation $\infty\in\Br_f$ is used. If $w\in C\cap B(z,4\varrho)$, the subarc of $\Sigma$ from $z$ to $w$ lies in $B(z,\varrho_0)$, and $g_z$ maps it to the lift of this arc under the covering $f^\tau|_C$ starting at $g_z(z)$. Hence $\theta(g_z(w))=\delta^{-\tau}\theta(w)$. Applied to $z=\tilde c$ this shows that every point $c''$ of $C\cap g_{\tilde c}(B(\tilde c,4\varrho))=g_{\tilde c}(C\cap B(\tilde c,4\varrho))$ lies in $\Sigma$ and satisfies $|\theta(c'')/\theta(c)-1|<1-\delta^{-1/2}$, so that $\delta^{-1/2}<\theta(c'')/\theta(c)<2-\delta^{-1/2}<\delta^{1/2}$. By \eqref{eq:round}, $g_{\tilde c}(B(\tilde c,2\varrho))\supset B(c,\ell_0)$ with $\ell_0=\min_{|y-\tilde c|=2\varrho}|g_{\tilde c}(y)-c|$. It remains to show $r(c)\le\ell_0/c'$.

Choose points $\tilde c=z_0,z_1,\dots,z_N=f(\tilde c)$ in order on the subarc of $\Sigma$ from $\tilde c$ to $f(\tilde c)$, with consecutive angular distances less than $\varepsilon_\theta'$ and $N\le N_0$, where $N_0$ depends only on $\delta,\theta^*,\varepsilon_\theta'$. These points lie in $I^*$. Then $|z_{i+1}-z_i|<\varrho$, and by the previous paragraph $g_{z_i}(z_{i+1})=g_{z_{i+1}}(z_{i+1})$. Both $g_{z_i}$ and $g_{z_{i+1}}$ are right inverses of $f^\tau$ on the convex set $B(z_i,\varrho_0)\cap B(z_{i+1},\varrho_0)$, and $f^\tau$ is a local homeomorphism on their images, so $g_{z_i}=g_{z_{i+1}}$ on $B(z_{i+1},2\varrho)$. With $\ell_i=\min_{|y-z_i|=2\varrho}|g_{z_i}(y)-g_{z_i}(z_i)|$, \eqref{eq:qs} on $\overline B(z_i,4\varrho)$ gives $|g_{z_i}(z_{i+1})-g_{z_i}(z_i)|\le H\ell_i$ and $\ell_{i+1}\le(\eta(3/2)+H)\ell_i$. Since $g_{z_0}(z_0)=c$ and $g_{z_N}(z_N)=f(c)$, summing gives $r(c)\le HN_0(\eta(3/2)+H)^{N_0}\ell_0$. The case $\theta(c)<0$ is the same.
\end{proof}

\begin{lemma}\label{lem:chi}
$r(c)/|c|\to0$ as $c\to q$ in $C$.
\end{lemma}

\begin{proof}
Suppose that there are $\nu_0>0$ and points $a_k\to q$ in $C$ with $r(a_k)\ge\nu_0\rho_k$, where $\rho_k=|a_k|$. Fix $P$ and let $k$ be so large that $H\rho_k<\min\{\rho_P,\rho_1\}$. By (F1) we have $m^*(\rho_k)\ge P$, so Lemma~\ref{lem:neutral} gives $\rho_k/H\le|f^p(a_k)|\le H\rho_k$ for $0\le p\le P$. Also by (F1), \eqref{eq:qs} holds for $f^p$ on $\overline B(H\rho_k)$, and with $(a,b,c)=(a_k,q,f(a_k))$ it gives
\[
|f^p(a_k)|\le\eta(1/\nu_0)\,|f^p(a_k)-f^{p+1}(a_k)|=\eta(1/\nu_0)\,r(f^p(a_k)),
\]
so $r(f^p(a_k))\ge\nu_1\rho_k$ with $\nu_1=1/(H\eta(1/\nu_0))$. For $p\ne p'$ the ratio $\theta(f^p(a_k))/\theta(f^{p'}(a_k))$ equals $\delta^{p-p'}$ by (F2), and so lies outside $(\delta^{-1/2},\delta^{1/2})$. Hence Lemma~\ref{lem:sep} gives $|f^p(a_k)-f^{p'}(a_k)|\ge c'\nu_1\rho_k$. Thus $\overline B(H\rho_k)$ contains $P+1$ points with mutual distances at least $c'\nu_1\rho_k$, which is impossible for large $P$.
\end{proof}

\subsection{Tangential convergence and locking}

\begin{proposition}\label{prop:always}
There is $j_2$ such that $d_j\le\varepsilon_0|x_j|$ and $d_j\le C_2\,r(c_j)$ for all $j\ge j_2$. Consequently $d_j/|x_j|\to0$. Thus, for every $x\in\Omega$ there is $C_x$ such that, for all large $k$, $\dist(f^k(x),C)\le C_x|f(c)-c|$ for every point $c\in C$ nearest to $f^k(x)$, and
\[
\dist(f^k(x),C)=o\bigl(|f^k(x)|\bigr)\qquad(k\to\infty),
\]
the latter uniformly for $x$ in compact subsets of $\Omega$.
\end{proposition}

\begin{proof}
By Lemma~\ref{lem:chi} there is $\rho_2>0$ with $4C_2C_0H\,r(c)\le\varepsilon_0|c|$ for $c\in C\cap B(\rho_2)$. Let $j\ge j_1$ be so large that $|x_i|<\rho_2/2$ for $i\ge j$. If $d_j\le\varepsilon_0|x_j|$, then by Proposition~\ref{prop:fund}
\[
d_j\le C_2r(c_j)\le\frac{\varepsilon_0}{4C_0H}|c_j|\le\frac{\varepsilon_0}{2C_0H}|x_j|,
\]
and by Lemma~\ref{lem:fat}(e) and Lemma~\ref{lem:neutral}, $d_{j+1}\le C_0d_j\le\frac{\varepsilon_0}{2H}|x_j|\le\frac{\varepsilon_0}2|x_{j+1}|$. So the condition $d_j\le\varepsilon_0|x_j|$ propagates from $j$ to $j+1$. By Theorem~\ref{thm:tang} it holds for some arbitrarily large $j$, hence for all $j\ge j_2$. Then $d_j\le C_2r(c_j)=o(|c_j|)=o(|x_j|)$. For a given $x\in\Omega$ apply this with $X=\{x\}$ in Lemma~\ref{lem:fat}. Any nearest point of $C$ to $x_j$ may be taken as $c_j$. The uniformity on a compact set $X\subset\Omega$ follows from the last assertion of Lemma~\ref{lem:fat}, because $\dist(y,C)\le d_j$ and $|y|\ge|x_j|-d_j$ for all $y\in V_j\supset f^{j+k_0}(X)$.
\end{proof}

\begin{proposition}[locking]\label{prop:lock}
For all $j\ge j_2$ and all $0\le m\le m^*(|x_j|)$,
\[
|f^m(c_j)-x_{j+m}|\le\kappa_1d_{j+m}\le\kappa_1C_2\,r(c_{j+m}).
\]
Moreover $r(c_j)\le(\kappa_1C_0+C_0+1)\,d_j\le(\kappa_1C_0+C_0+1)A_0\dist(x_j,C)$ for all $j\ge j_2$.
\end{proposition}

\begin{proof}
Since $d_j\le\varepsilon_0|x_j|\le|x_j|/18$, we have $B(c_j,4d_j)\subset B(2|x_j|)$, on which $f^m$ is injective. So the first statement is Step~1 of the proof of Lemma~\ref{lem:return} with $F=f^m$. For the second, the case $m=1$ and Lemma~\ref{lem:fat}(e), (f) give
\[
r(c_j)\le|f(c_j)-x_{j+1}|+|x_{j+1}-x_j|+|x_j-c_j|\le\kappa_1d_{j+1}+C_0d_j+d_j\le(\kappa_1C_0+C_0+1)\,d_j ,
\]
and $d_j\le A_0\dist(x_j,C)$ by Lemma~\ref{lem:fat}(b).
\end{proof}

So for $m\le m^*(|x_j|)$, a time that tends to infinity, the orbit of $x_j$ stays within a bounded number of fundamental arcs of the orbit of the Julia point $c_j$, and its distance from $C$ is comparable with the size of the fundamental arc next to it. But the orbit of $c_j$ is moving away from $q$ along $C$, in the sense that its angle grows like $\delta^m$, while $x_j\to q$.

\subsection{Folding}

\begin{theorem}[folding]\label{thm:fold}
Put $C_3=(1+\kappa_1)C_2$. For every $M\ge1$ and every $\varepsilon>0$ there are points $a,c\in\Sigma\setminus\{q\}$ with $|a|,|c|<\varepsilon$,
\[
|a-c|\le C_3\,|f(c)-c|\qquad\text{and}\qquad|\theta(a)|\ge\delta^M|\theta(c)| .
\]
\end{theorem}

\begin{proof}
For $j\ge j_2$ we have $c_j\ne q$, because $|x_j-c_j|\le d_j<|x_j|$. Since $\theta(c_j)\to0$, there are infinitely many $j$ with $|\theta(c_{j+M})|\le|\theta(c_j)|$. Take such a $j\ge j_2$, so large that $m^*(|x_j|)\ge M$ and $3H|x_j|<\varepsilon$, and put $a=f^M(c_j)$, $c=c_{j+M}$. Then $\theta(a)=\delta^M\theta(c_j)$ by \eqref{eq:theta}, since $f^i(c_j)\in U\cup f(U)$ for $i\le M$. By Propositions~\ref{prop:lock} and \ref{prop:always},
\[
|a-c|\le|a-x_{j+M}|+|x_{j+M}-c|\le(\kappa_1+1)d_{j+M}\le C_3r(c),
\]
and $|a|,|c|\le|x_{j+M}|+(\kappa_1+1)d_{j+M}<\varepsilon$ for large $j$, by Lemma~\ref{lem:neutral} and Proposition~\ref{prop:always}.
\end{proof}

\begin{lemma}\label{lem:atq}
For every $\beta\ge1$ and every $\varepsilon>0$ there are points $a,c\in\Sigma\cap B(\varepsilon)$ such that the subarc $\gamma$ of $\Sigma$ with endpoints $a$ and $c$ satisfies $\diam\gamma>\beta|a-c|$.
\end{lemma}

\begin{proof}
Suppose that $\beta\ge1$ and $\varepsilon>0$ are such that $\diam\gamma\le\beta|a-c|$ for all $a,c\in\Sigma\cap B(\varepsilon)$, where $\gamma$ is the subarc of $\Sigma$ with endpoints $a$ and $c$. Put $\omega=\beta(1+\kappa_1)+1$, $M=N_2(\omega)+1$, and take $j$, $a=f^M(c_j)$, $c=c_{j+M}$ as in the proof of Theorem~\ref{thm:fold}, for this $\varepsilon$, with $j$ so large that Lemma~\ref{lem:return} applies at time $j+M$ with this $\omega$ and $P=M$. This is possible because $d_j/|x_j|\to0$. Then $a,c\in\Sigma\cap B(\varepsilon)$, so the subarc $\gamma$ of $\Sigma$ between $a$ and $c$ satisfies $\diam\gamma\le\beta|a-c|\le\beta(1+\kappa_1)d_{j+M}$, and $\gamma\subset B(c_{j+M},\omega d_{j+M})$.

If $\theta(a)\theta(c)<0$, then $q\in\gamma$, so $|c|\le\beta(1+\kappa_1)d_{j+M}<\omega d_{j+M}$. This is impossible, because $c=c_{j+M}$ and $|c_{j+M}|>2\lambda d_{j+M}$, as was shown at the start of the proof of Lemma~\ref{lem:return}, and $\omega\le\lambda/2$.

Otherwise $\gamma$ consists of the points of $\Sigma$ with angles between $\theta(c)$ and $\theta(a)=\delta^M\theta(c_j)$, and $|\theta(c)|\le|\theta(c_j)|$, so $\gamma$ contains $f^p(c_j)$ for $0\le p\le M$. Thus $c_j$ lies in $\cA=C\cap B(c_{j+M},\omega d_{j+M})$ and $f^p(c_j)\in B(c_{j+M},\omega d_{j+M})$ for $0\le p\le M$: the set $\mathcal R$ of Lemma~\ref{lem:return}, at time $j+M$, has at least $M+1>N_2(\omega)$ elements, a contradiction.
\end{proof}

So bounded turning fails in every neighbourhood of $q$. The proof of Theorem~\ref{thm:main} below carries this to every subarc of $C$.

\subsection{Proofs of Theorems~\ref{thm:approach} and \ref{thm:main}}

\begin{proof}[Proof of Theorem~\ref{thm:approach}]
The chart is the one fixed in Section~\ref{sec:fat}. Part (1) is Lemma~\ref{lem:neutral}. Its proof uses only that $f$ is injective on $U$ and that $f(U)$ is bounded. Part (3) is Corollary~\ref{cor:step}, with Lemma~\ref{lem:fat} applied to $X=\{x\}$. Section~\ref{sec:fat} does not use the sign of $\delta$. For part (2), let $X\subset\Omega$ be compact and apply Proposition~\ref{prop:always} to the map $f^2$, in the same chart, and to the compact set $X\cup f(X)$. Part (4), where $\delta>0$, is Propositions~\ref{prop:always} and \ref{prop:lock} and Theorem~\ref{thm:fold} for $f$ itself.
\end{proof}

\begin{proof}[Proof of Theorem~\ref{thm:main}]
Let $f$ be uqr on $\Sph^n$, $n\ge3$, with $\J(f)=C$ a topological circle. Then $\J(f^2)=C$ and $f^2|_C$ has degree $\delta^2\ge4$. So, replacing $f$ by $f^2$, we may assume that $\delta\ge2$, and we work in the chart of Section~\ref{sec:fat}. On the compact set $C$ the chordal and Euclidean metrics are bi-Lipschitz equivalent, so it is enough to consider the Euclidean metric.

Suppose that $I\subset C$ is a subarc with more than one point which is of bounded turning, with constant $\beta$, and let $I^\circ$ be $I$ without its endpoints. By Lemma~\ref{lem:conj} there is $m$ with $f^m(I^\circ)=C$, so there is $p\in I^\circ$ with $f^m(p)=q$. By Theorem~\ref{thm:A}(1), $f^m$ is a local homeomorphism near $C$. Choose $r>0$ so small that $\varphi=f^m|_{B(p,2r)}$ is injective with bounded image and $C\cap B(p,r)\subset I^\circ$. Then $\varphi$ is a $K$-quasiconformal embedding of $B(p,2r)$ into $\R^n$, so \eqref{eq:qs} holds for $\varphi$ on $\overline B(p,r)$. Let $I'\subset I^\circ\cap B(p,r)$ be a closed subarc which contains $p$ in its interior, so small that $\varphi(I')\subset\Sigma$.

Since $f^{-m}(C)=C$, the map $\varphi$ takes $C\cap B(p,r)$ homeomorphically onto $C\cap\varphi(B(p,r))$, which is a neighbourhood of $q$ in $C$. So $\varphi(I')$ is a subarc of $\Sigma$ which contains $q$ in its interior, and there is $\varepsilon>0$ with $\Sigma\cap B(\varepsilon)\subset\varphi(I')$. Let $\hat a=\varphi(a)$ and $\hat c=\varphi(c)$ be points of $\Sigma\cap B(\varepsilon)$, with $a,c\in I'$. The subarc $\gamma$ of $\Sigma$ with endpoints $\hat a$ and $\hat c$ is the image under $\varphi$ of the subarc $I[a,c]$ of $I$ with endpoints $a$ and $c$. For $b\in I[a,c]$ we have $|a-b|\le\diam I[a,c]\le\beta|a-c|$, so \eqref{eq:qs} gives $|\hat a-\varphi(b)|\le\eta(\beta)\,|\hat a-\hat c|$. Hence
\[
\diam\gamma\le2\eta(\beta)\,|\hat a-\hat c|\qquad\text{for all }\hat a,\hat c\in\Sigma\cap B(\varepsilon).
\]
This contradicts Lemma~\ref{lem:atq}, applied with $2\eta(\beta)$ in place of $\beta$. So no subarc of $C$ with more than one point is of bounded turning.

Finally, suppose that $C$ itself is of bounded turning, with constant $\beta$. Choose a subarc $I\subset C$ with more than one point, so small that $\beta\diam I<\diam(C\setminus I)$. For distinct $a,c\in I$, the subarc of $C$ with endpoints $a$ and $c$ which is not contained in $I$ contains $C\setminus I$, so its diameter is larger than $\beta|a-c|$. Hence the other one, which is $I[a,c]$, has diameter at most $\beta|a-c|$, and $I$ is of bounded turning. This contradicts what has been proved.
\end{proof}

\section{Proof of Theorem~\ref{thm:C}}\label{sec:C}

Let $\LF\subset C$ be the set of points at which $C$ is locally flat. It is open in $C$.

\medskip\noindent\emph{Step 1: $f(\LF)=\LF=f^{-1}(\LF)$.}
By Theorem~\ref{thm:A}(1), each $x\in C$ has a neighbourhood $W$ on which $f$ is a homeomorphism onto an open set. Since $f^{-1}(C)=C$ we have $f(W\cap C)=f(W)\cap C$, so $f$ is a homeomorphism of pairs $(W,W\cap C)\to(f(W),f(W)\cap C)$. Local flatness being a local property of the pair, $x\in\LF$ if and only if $f(x)\in\LF$.

\medskip\noindent\emph{Step 2: $\LF=\emptyset$ or $\LF=C$.}
Suppose $x_0\in\LF$ and choose an open arc $A\ni x_0$ of $C$ with $A\subset\LF$. By Lemma~\ref{lem:conj}, $f^m(A)=C$ for some $m$, so by Step~1 every point of $C$ lies in $\LF$.

\medskip\noindent\emph{Step 3: if $\LF=C$ and $n\ge4$, then $C$ is unknotted.}
A locally flat circle in $\Sph^n$, $n\ge4$, is the image of a round circle under a homeomorphism of $\Sph^n$, by Gluck \cite{Gl} for $n=4$ and Stallings \cite{St} for $n\ge5$.

\medskip\noindent\emph{Step 4: if $\LF=C$ and $n=3$, then $C$ is tame and unknotted.}
Tameness is \cite{Bi54,Mo}. Let $\Pi=\pi_1(\Omega,b)$. Since $C$ is tame, $\Omega$ deformation retracts onto a compact $3$-manifold, so $\Pi$ is finitely generated. Moreover $\Pi$ is torsion free, and we must show $\Pi\cong\Z$ \cite{Pa}. Local flatness at $q$ provides a neighbourhood $B$ of $q$ with $(B,B\cap C)$ homeomorphic to a round ball with a diameter, so that $\pi_1(B\setminus C)\cong\Z$. Choose loops $\gamma_1,\dots,\gamma_r$ at $b$ generating $\Pi$ and let $\Gamma=\bigcup\gamma_j$. By Theorem~\ref{thm:A}(3), $f^k(\Gamma)\subset B$ for all large $k$. For such $k$ the loops $f^k\circ\gamma_j$ are based at $b_k=f^k(b)\in B\setminus C$ and lie in $B\setminus C$, so $f^k_*(\Pi)$ is contained in the image of $\pi_1(B\setminus C,b_k)\to\pi_1(\Omega,b_k)$, a cyclic group. On the other hand $f^k|_\Omega$ is proper, open and surjective, so $f^k_*(\Pi)$ has finite index in $\pi_1(\Omega,b_k)\cong\Pi$ \cite[Proposition 2.1]{BGHM}. Thus $\Pi$ has an infinite cyclic subgroup of finite index ($\Pi$ is infinite, because its abelianisation is $H_1(\Omega)\cong\Z$), so $\Pi$ has two ends, and a torsion free group with two ends is infinite cyclic \cite[Theorem 5.12]{SW}. Hence $\Pi\cong\Z$ and $C$ is unknotted. \qed

\begin{remark}
For $n=3$, since $f$ is open of degree $d\ge2$ with $f^{-1}(C)=C$, \cite[Corollary 7.4]{BGHM} already shows, without reference to the dynamics, that a tame $C$ is a torus knot or the unknot. Step~4 excludes the torus knots by dynamical means. The argument of Step~4 also gives, without any tameness assumption, that for every neighbourhood $B$ of $q$ and every finitely generated subgroup $\Pi_0\le\pi_1(\Omega)$, some $f^k_*(\Pi_0)$ is conjugate into the image of $\pi_1(B\setminus C)$. This is a strong self-similarity property of $C$ at $q$, but we do not know how to use it to decide whether the wild alternative in Theorem~\ref{thm:C} can occur.
\end{remark}

\section{Arcs}\label{sec:arcs}

In this section we first record what the results of Sections~\ref{sec:prelim} and \ref{sec:lemmas} force when the Julia set is an arc, and then prove Theorem~\ref{thm:seg}. The notation of Sections~\ref{sec:fat} and \ref{sec:lock} is not used here, and some letters are used afresh.

\subsection{What an arc Julia set forces}

\begin{proposition}\label{prop:arc}
Let $f$ be uniformly quasiregular of degree $d\ge2$ on $\Sph^n$, $n\ge2$, and suppose that $\J(f)$ is an arc $\gamma$. Then:
\begin{enumerate}
\item[\textup{(1)}] $f$ maps the endpoints of $\gamma$ to endpoints. Exactly $d-1$ other points $p_1,\dots,p_{d-1}$ of $\gamma$ are mapped to endpoints. They cut $\gamma$ into $d$ subarcs, the \emph{laps}, each of which is mapped homeomorphically onto $\gamma$, and $f|_\gamma$ is topologically conjugate to the piecewise linear map of $[0,1]$ with $d$ full laps and the same pattern of increasing and decreasing laps.
\item[\textup{(2)}] $\gamma\cap\Br_f=\{p_1,\dots,p_{d-1}\}$, and $i(p_k,f)=2$ for each $k$.
\item[\textup{(3)}] $\Sph^n\setminus\gamma$ is the Fatou set. It is connected and completely invariant, all its reduced homology groups vanish, and it is the basin of an attracting or superattracting fixed point, or a parabolic basin.
\end{enumerate}
\end{proposition}

So an arc Julia set meets the branch set, in contrast with Theorem~\ref{thm:A}(1), but $f$ is a local homeomorphism at every point of the arc other than the turning points $p_k$, including the endpoints. By (3) there is no analogue of Theorem~\ref{thm:A}(2).

\begin{proof}
We use $f(\gamma)=\gamma=f^{-1}(\gamma)$ and identify $\gamma$ with $[0,1]$.

\emph{$f|_\gamma$ is open.} If $V\subset\gamma$ is relatively open, then $N=\Sph^n\setminus(\gamma\setminus V)$ is open with $N\cap\gamma=V$, and $f(V)=f(N)\cap\gamma$ because $f^{-1}(\gamma)=\gamma$. So $f(V)$ is relatively open in $\gamma$. This is the argument of Lemma~\ref{lem:cover}.

\emph{Endpoints.} Suppose that $f(0)\in(0,1)$. For every $\varepsilon>0$ the set $f([0,\varepsilon))$ is an interval which is a neighbourhood of $f(0)$, so there are $t_1,t_2\in(0,\varepsilon)$ with $f(t_1)<f(0)<f(t_2)$, and then there is a point between $t_1$ and $t_2$ which is mapped to $f(0)$. So $f^{-1}(f(0))$ is infinite, which is impossible. Hence $f(0)\in\{0,1\}$, and likewise $f(1)\in\{0,1\}$.

\emph{Laps.} Let $Z$ be the set of points of $(0,1)$ which are mapped to $\{0,1\}$. It is finite. At a point of $(0,1)\setminus Z$ the open map $f|_\gamma$ takes a value in $(0,1)$, so it has no local extremum there. As in the proof of Lemma~\ref{lem:cover}, $f|_\gamma$ is strictly monotone on each component $\Lambda$ of $(0,1)\setminus Z$. The image $f(\Lambda)$ is an open subinterval of $(0,1)$ whose two ends are the values of $f$ at the ends of $\Lambda$, which lie in $\{0,1\}$. So $f(\Lambda)=(0,1)$, and $f$ maps the closure of $\Lambda$ homeomorphically onto $\gamma$. These closures are the laps.

\emph{Indices.} The local index is constant on each component $\Lambda$ of $(0,1)\setminus Z$. Indeed, let $x\in\Lambda$ and let $U=U(x,f,r)$ be a normal neighbourhood with $U\cap\gamma\subset\Lambda$. A point $y\in\gamma\cap B(f(x),r)$ has all its preimages in $\gamma$, so those in $U$ lie in $\Lambda$. There is exactly one, because $f|_\Lambda$ is injective, and by the normal neighbourhood property its index is $i(x,f)$. These preimages fill a neighbourhood of $x$ in $\Lambda$. Call the constant $i_\Lambda$.

If $n=2$, the branch set is discrete, so $i_\Lambda=1$ for every $\Lambda$. Let $n\ge3$. Suppose that $i_\Lambda\ge2$ for some $\Lambda$, and let $g\colon\gamma\to\overline\Lambda$ be the inverse of $f|_{\overline\Lambda}$. For $m\ge1$ the arc $g^m([\tfrac13,\tfrac23])$ has more than one point. If $x$ lies in it, then the points $x,f(x),\dots,f^{m-1}(x)$ lie in $\overline\Lambda$, and none of them is an end of $\Lambda$, because the ends are mapped into the forward invariant set $\{0,1\}$ and $f^m(x)\notin\{0,1\}$. So $i(x,f^m)=i_\Lambda^m\ge2^m$ on this arc, which contradicts the first statement of Lemma~\ref{lem:index} when $m$ is large. Hence $i_\Lambda=1$ for every $\Lambda$. A point of $(0,1)$ has exactly one preimage in each component $\Lambda$ and no others, and the indices add up to $d$. So there are $d$ laps, and $Z$ has $d-1$ points.

Let $e$ be an endpoint of $\gamma$, and let $U=U(e,f,r)$ be a normal neighbourhood so small that $U\cap\gamma$ lies in the lap which contains $e$ and contains no point of $Z$. A point $y\ne f(e)$ of $\gamma\cap B(f(e),r)$ has exactly one preimage in $U$, of index one, so $i(e,f)=1$. Let $p\in Z$, and let $U=U(p,f,r)$ be a normal neighbourhood so small that $U\cap\gamma$ lies in the union of the two laps which contain $p$ and contains no endpoint of $\gamma$ and no other point of $Z$. Let $y\ne f(p)$ be a point of $\gamma$ so close to the endpoint $f(p)$ that the subarc of $\gamma$ from $f(p)$ to $y$ lies in $B(f(p),r)$. Each of the two laps contains one preimage of $y$, and it is joined to $p$ by a subarc of the lap whose image is the subarc from $f(p)$ to $y$. Since $U$ is the component of $f^{-1}(B(f(p),r))$ which contains $p$, both preimages lie in $U$. They have index one, and there are no other preimages of $y$ in $U$, so $i(p,f)=2$. This proves (2), and (1) except for the conjugacy.

\emph{Conjugacy.} Number the laps, which are closed arcs, as $\Lambda_1,\dots,\Lambda_d$ in order along $\gamma$, put $J_k=[(k-1)/d,k/d]$, and let $T\colon[0,1]\to[0,1]$ map each $J_k$ linearly onto $[0,1]$, increasing if $f|_{\Lambda_k}$ is increasing and decreasing otherwise. Consecutive laps have opposite monotonicity, because $f$ maps their common endpoint to an endpoint of $\gamma$, so $T$ is well defined at the points $k/d$. For a word $\mathbf w=k_0k_1\cdots k_m$ in the letters $1,\dots,d$ put
\[
\Lambda_{\mathbf w}=\{x\in\gamma:f^i(x)\in\Lambda_{k_i},\ 0\le i\le m\},\qquad J_{\mathbf w}=\{y\in[0,1]:T^i(y)\in J_{k_i},\ 0\le i\le m\}.
\]
Since $\Lambda_{k_0k_1\cdots k_m}=(f|_{\Lambda_{k_0}})^{-1}(\Lambda_{k_1\cdots k_m})$, and likewise for $T$, induction on $m$ shows that the sets $\Lambda_{\mathbf w}$, for words of a given length $m+1$, are subarcs with more than one point which cover $\gamma$ and meet only in endpoints, that the same holds for the intervals $J_{\mathbf w}$ in $[0,1]$, and that the two families are arranged in the same order. Each $J_{\mathbf w}$ has length $d^{-m-1}$. A point $x\in\gamma$ lies in one set $\Lambda_{\mathbf w}$ of a given length, or in two adjacent ones. The corresponding intervals $J_{\mathbf w}$ then coincide or share an endpoint, and every word $\mathbf w$ with $x\in\Lambda_{\mathbf w}$ extends to a longer word with the same property. So the intersections of the intervals $J_{\mathbf w}$, over the words of length $m+1$ with $x\in\Lambda_{\mathbf w}$, are nonempty, nested, and of diameter at most $d^{-m-1}$. Hence there is a unique map $h\colon\gamma\to[0,1]$ with $h(\Lambda_{\mathbf w})\subset J_{\mathbf w}$ for all words $\mathbf w$. It is non-decreasing and its image is dense, so it is a continuous surjection, and $h\circ f=T\circ h$ because $f(\Lambda_{k_0k_1\cdots k_m})\subset\Lambda_{k_1\cdots k_m}$ and $T(J_{k_0k_1\cdots k_m})=J_{k_1\cdots k_m}$. If $h$ were constant on a subarc $I$ of $\gamma$ with more than one point, then $\bigcup_kf^k(I)$ would lie in the preimage under $h$ of a countable set, whose complement in $\gamma$ is uncountable. But by \eqref{eq:blowup}, applied as in the proof of Lemma~\ref{lem:cofinite}, the set $\gamma\setminus\bigcup_kf^k(I)$ is finite. So $h$ is a homeomorphism, as in Lemma~\ref{lem:conj}.

\emph{(3).} An arc has the \v Cech cohomology of a point, so by Alexander duality \cite[VI.8]{Br} its complement in $\Sph^n$ is connected and has vanishing reduced homology. So $\Sph^n\setminus\gamma$ is the Fatou set, and it is a single completely invariant component, on which $f$ is not injective, as in the proof of Theorem~\ref{thm:A}(3). So case (c) of Theorem~\ref{thm:HMM} does not occur, and (a) and (b) are the two possibilities.
\end{proof}

In the plane the model is the Chebyshev polynomial $u\mapsto u^2-2$ on $[-2,2]$, for which the complement of the Julia set is a superattracting basin. Closer to what follows is the family of quadratic rational maps
\[
R_a(u)=\frac{u^2+2au+2a^2-2}{au+1+a^2},\qquad 0<|a|<1,\ a\in\R,
\]
which is induced on $u=z+1/z$ by the Blaschke product $z\mapsto z(z+a)/(1+az)$. The Julia set of $R_a$ is $[-2,2]$, its complement is the basin of the attracting fixed point $\infty$, of multiplier $a$, and the critical point $-2a$ in the Julia set is mapped to $-2$ and then to the fixed endpoint $2$. The map which we now construct has this orbit structure in every dimension. It is a conformal trap construction in the style of Iwaniec and Martin \cite{IM96}: a folding map which is a similarity near the segment, except in two wedges at the turning point, followed by a quasiconformal map which sends everything far from the segment into a trap. What makes this possible when the Julia set is connected is that an orbit near the segment passes through the wedges at most once.

\subsection{The folding map}
\begin{figure}[ht]
\centering
\begin{tikzpicture}[scale=1.7,>=stealth]
\fill[gray!25] (0,0) -- (50:1.25) arc (50:130:1.25) -- cycle;
\fill[gray!25] (0,0) -- (230:1.25) arc (230:310:1.25) -- cycle;
\foreach \a in {50,130,230,310} \draw[densely dashed] (0,0) -- (\a:1.25);
\draw[gray] (-1,0.13) -- (1,0.13) arc (90:-90:0.13) -- (-1,-0.13) arc (270:90:0.13);
\draw[very thick] (-1,0) -- (1,0);
\fill (0,0) circle (1.1pt); \fill (-1,0) circle (1.1pt); \fill (1,0) circle (1.1pt);
\node[below] at (-1.05,-0.13) {\small$-e_1$};
\node[below] at (1.05,-0.13) {\small$e_1$};
\node at (-0.8,0.55) {$Q_-$};
\node at (0.8,0.55) {$Q_+$};
\node at (0,0.85) {$E$};
\node at (0,-0.85) {$E$};
\node[gray] at (-0.55,-0.3) {\small$N_0$};
\draw[->] (1.6,0.3) -- (2.7,0.3);
\node[above] at (2.15,0.3) {\small$f_0$};
\begin{scope}[xshift=5.5cm]
\fill[gray!25] (-1,0) -- ++(50:1.25) arc (50:310:1.25) -- cycle;
\draw[densely dashed] (-1,0) -- ++(50:1.25);
\draw[densely dashed] (-1,0) -- ++(310:1.25);
\draw[very thick] (-1,0) -- (1,0);
\fill (-1,0) circle (1.1pt); \fill (1,0) circle (1.1pt);
\node[left] at (-1.03,0) {\small$-e_1$};
\node[below] at (1,0) {\small$e_1$};
\node at (0.45,0.5) {\small$f_0(Q_+)=f_0(Q_-)$};
\node at (-1.75,0.35) {\small$f_0(E)$};
\end{scope}
\end{tikzpicture}
\caption{The folding map $f_0$ in the plane $t=0$, schematically (lengths on the right are halved). Left: the sectors $Q_\pm$, on which $f_0$ is a similarity of ratio two, and the wedges $E$, on which angles at the axis $\{z=0\}$ are stretched by the factor $\sigma$. Right: both sectors go onto the sector with vertex $-e_1$ which contains $L$, and the wedges onto its complement. The neighbourhood $N_0$ of $L$ meets $E$ only near $0$.}\label{fig:foldmap}
\end{figure}
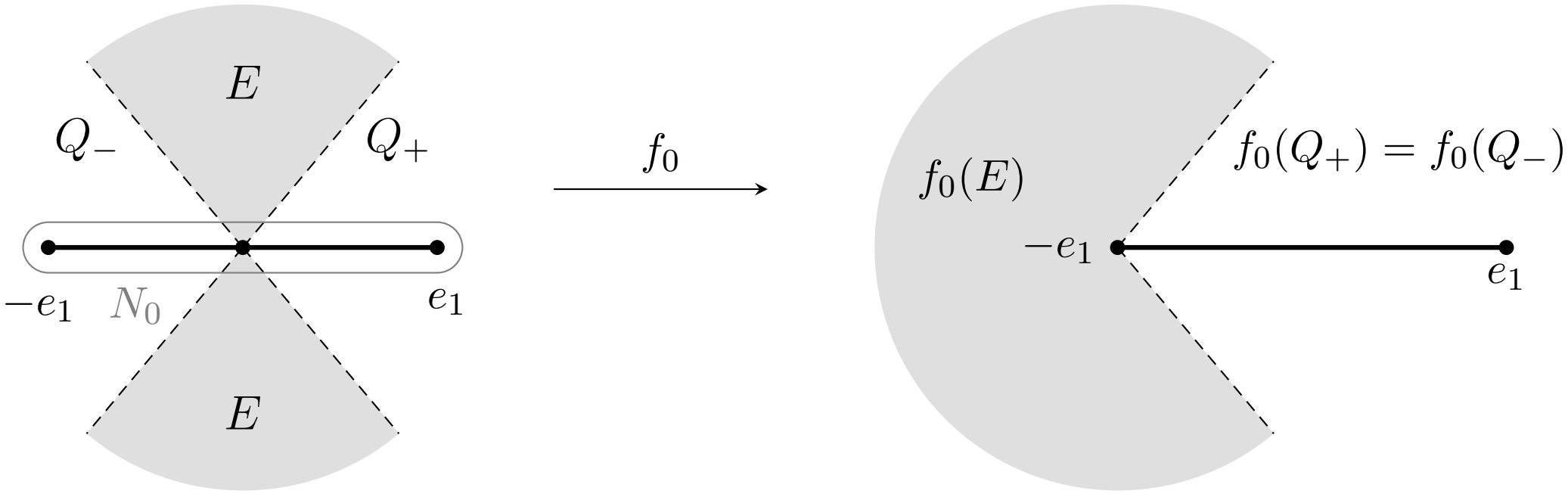

Let $n\ge2$. From here to the end of the section, norms, balls and distances are Euclidean. We write $\R^n=\C\times\R^{n-2}$, with points $x=(z,t)$ and $z=re^{i\phi}$, so that $e_1=(1,0)$ and $L=\{se_1:-1\le s\le1\}$. Put
\[
D(x)=\dist(x,L)\qquad(x\in\R^n).
\]
Fix $\phi_0\in(0,\pi/2)$ and put
\[
s_0=\sin\phi_0,\qquad\sigma=\frac{2(\pi-\phi_0)}{\pi-2\phi_0}>2 .
\]
Let $\alpha\colon\R\to\R$ be the continuous piecewise linear function determined by
\[
\alpha(\phi)=\phi\ \ (|\phi|\le\phi_0),\qquad
\alpha(\phi)=\phi_0+\sigma(\phi-\phi_0)\ \ (\phi_0\le\phi\le\pi-\phi_0),\qquad
\alpha(\phi+\pi)=\alpha(\phi)+2\pi .
\]
The definitions agree at $\phi=\pi-\phi_0$, because $\phi_0+\sigma(\pi-2\phi_0)=2\pi-\phi_0=\alpha(-\phi_0)+2\pi$. Thus $\alpha$ is an increasing homeomorphism of $\R$ with
\begin{equation}\label{eq:alpha}
1\le\alpha'\le\sigma\ \text{ a.e.},\qquad\alpha(\phi)=\phi+\pi\ \ (|\phi-\pi|\le\phi_0),\qquad\alpha(\phi)-\alpha(\phi')\in2\pi\Z\iff\phi-\phi'\in\pi\Z .
\end{equation}
Define
\[
w(re^{i\phi},t)=(re^{i\alpha(\phi)},t)\quad(r>0),\qquad w(0,t)=(0,t),\qquad w(\infty)=\infty,
\]
and let $\tau(z,t)=(-z,t)$. Let
\[
Q_+=\{(re^{i\phi},t):r>0,\ |\phi|<\phi_0\},\qquad Q_-=\tau(Q_+),\qquad E=\R^n\setminus(Q_+\cup Q_-).
\]
So $Q_\pm$ are open sectors around the two halves of the line $\R e_1$, and $E$ consists of two closed wedges around the hyperplane $\{\operatorname{Re}z=0\}$, which meet along $\{z=0\}$. Finally put
\[
f_0(x)=2w(x)-e_1\quad(x\in\R^n),\qquad f_0(\infty)=\infty .
\]
See Figure~\ref{fig:foldmap}.

\begin{lemma}\label{lem:fold}
\begin{enumerate}[label=\textup{(\alph*)}]
\item The map $w$ is quasiregular on $\Sph^n$, of degree two, with $K(w)\le\sigma^{n-1}$ and branch set $\{z=0\}\cup\{\infty\}$. It is locally bi-Lipschitz on $\R^n\setminus\{z=0\}$. Moreover $|w(x)|=|x|$, $w=\id$ on $Q_+$, $w=\tau$ on $Q_-$, and $w(x)=w(x')$ if and only if $x'\in\{x,\tau(x)\}$.
\item $f_0(x)=2x-e_1$ on $Q_+$ and $f_0(x)=2\tau(x)-e_1$ on $Q_-$. Moreover $B(e_1,s_0)\subset Q_+$ and $B(-e_1,s_0)\subset Q_-$.
\item $f_0(se_1)=(2|s|-1)e_1$ for $s\in\R$, and $f_0^{-1}(L)=L$.
\item $D(f_0(x))\ge2D(x)$ for all $x\in\R^n$.
\item $D(x)\ge s_0|x|$ for all $x\in E$.
\end{enumerate}
\end{lemma}

\begin{proof}
(a) The planar map $w_0(re^{i\phi})=re^{i\alpha(\phi)}$ is the composition of the homeomorphism $re^{i\phi}\mapsto re^{i\alpha(\phi)/2}$ of $\C$ with $re^{i\psi}\mapsto re^{2i\psi}$. So $w=w_0\times\id$ is continuous, discrete, open and sense preserving, of degree two, with branch set $\{z=0\}$, and the last assertion of (a) follows from \eqref{eq:alpha}. Since $\alpha$ is bi-Lipschitz, $w$ is locally Lipschitz on $\R^n$, hence in $W^{1,n}_{\mathrm{loc}}$, and locally bi-Lipschitz off $\{z=0\}$. At a point with $r>0$ at which $\alpha$ is differentiable at $\phi$, that is, off $\partial Q_+\cup\partial Q_-$, the matrix of $Dw$ with respect to the orthonormal frames $(\partial_r,r^{-1}\partial_\phi,\partial_t)$ at $x$ and at $w(x)$ is diagonal with entries $(1,\alpha'(\phi),1,\dots,1)$. So $w$ is quasiregular on $\R^n$, and its outer and inner dilatations at such a point are $\alpha'(\phi)^{n-1}\le\sigma^{n-1}$ and $\alpha'(\phi)\le\sigma$. By \eqref{eq:alpha} and the definition of $\alpha$, $w=\id$ on $Q_+$ and $w=\tau$ on $Q_-$. Clearly $|w(x)|=|x|$ and $w(\lambda x)=\lambda w(x)$ for $\lambda>0$, so $w$ commutes with the inversion $x\mapsto x/|x|^2$, and it is quasiregular near $\infty$, with $i(\infty,w)=i(0,w)=2$.

(b) The formulas follow from (a). The projection of $B(e_1,s_0)$ to the $z$-plane is the open disc of radius $s_0=\sin\phi_0$ about $1$. The two tangent lines to this disc from the origin make the angle $\phi_0$ with the positive real axis, so its points have $r>0$ and $|\phi|<\phi_0$. Thus $B(e_1,s_0)\subset Q_+$, and $B(-e_1,s_0)=\tau(B(e_1,s_0))\subset Q_-$.

(c) Since $\alpha(0)=0$ and $\alpha(\pi)=2\pi$, we have $w(se_1)=|s|e_1$ and $f_0(se_1)=(2|s|-1)e_1$. Next, $f_0(x)\in L$ exactly when $w(x)\in\{se_1:0\le s\le1\}$, that is, when $t=0$, $r\le1$, and either $r=0$ or $\alpha(\phi)\in2\pi\Z$. By \eqref{eq:alpha} the last condition is $\phi\in\pi\Z$. Hence $f_0^{-1}(L)=L$.

(d) For $r\ge0$ and $\psi\in[0,\pi]$ let $p(r,\psi)$ be the distance in $\C$ from $re^{i\psi}$ to the segment $[0,1]$. For each $s\ge0$ the quantity $|re^{i\psi}-s|^2=r^2-2rs\cos\psi+s^2$ is non-decreasing in $\psi\in[0,\pi]$, hence so is $p(r,\psi)$. Let $x=(re^{i\phi},t)$ with $r>0$, and let $\psi'\in[0,\pi]$ be the distance from $\phi$ to $0$ in $\R/2\pi\Z$. The distance from $re^{i\phi}$ to $[0,1]$ is $p(r,\psi')$ and, by reflection, its distance to $[-1,0]$ is $p(r,\pi-\psi')$. So, with $\psi_x=\min\{\psi',\pi-\psi'\}$, monotonicity gives
\[
D(x)^2=|t|^2+p(r,\psi_x)^2 .
\]
Let $\psi\in[0,\pi]$ be the distance from $\alpha(\phi)$ to $0$ in $\R/2\pi\Z$. We claim that $\psi\ge\psi_x$. By the relation $\alpha(\phi+\pi)=\alpha(\phi)+2\pi$ we may take $\phi\in[0,\pi]$. Since $\alpha(0)=0$, $\alpha(\pi)=2\pi$ and $\alpha'\ge1$, we have $\alpha(\phi)\ge\phi$ and $2\pi-\alpha(\phi)\ge\pi-\phi$, so $\psi=\min\{\alpha(\phi),2\pi-\alpha(\phi)\}\ge\min\{\phi,\pi-\phi\}=\psi_x$. Therefore
\[
\dist\bigl(w(x),\{se_1:0\le s\le1\}\bigr)^2=|t|^2+p(r,\psi)^2\ge|t|^2+p(r,\psi_x)^2=D(x)^2 .
\]
The same holds when $r=0$, where $w(x)=x$ and both sides equal $|t|^2$. Since $f_0(x)=2w(x)-e_1$ and $L=2\{se_1:0\le s\le1\}-e_1$, the left-hand side is $D(f_0(x))^2/4$.

(e) If $r=0$ then $D(x)=|t|=|x|$. If $r>0$ and $x\in E$, then the distance from $re^{i\phi}$ to $[-1,1]$ is at least its distance $r|\sin\phi|\ge rs_0$ to the real axis, so $D(x)^2\ge|t|^2+s_0^2r^2\ge s_0^2|x|^2$.
\end{proof}

By Lemma~\ref{lem:fold}, $f_0$ is a quasiregular map of $\Sph^n$ of degree two, with $K(f_0)\le\sigma^{n-1}$ and $\Br_{f_0}=\{z=0\}\cup\{\infty\}$, and it is a similarity of ratio $2$ on each of the sectors $Q_\pm$. All its distortion is carried by the wedges $E$, which meet $L$ only at the turning point $0$.

\subsection{Orbits near the segment}
Fix $\varepsilon$ with $0<\varepsilon\le s_0^2/4$, and put
\[
N_1=\{x\in\R^n:D(x)<\varepsilon\},\qquad N_0=f_0^{-1}(N_1),\qquad N_2=f_0(N_1).
\]
By Lemma~\ref{lem:fold}(d),
\begin{equation}\label{eq:tubes}
L\subset N_0\subset\{D<\varepsilon/2\},\qquad\{D\le3\varepsilon/2\}\subset N_2 .
\end{equation}
For the second inclusion, a point $y$ with $D(y)\le3\varepsilon/2$ is $f_0(x)$ for some $x$, and $D(x)\le3\varepsilon/4<\varepsilon$. Since $\tau(N_1)=N_1$, Lemma~\ref{lem:fold}(a) gives $f_0^{-1}(N_2)=N_1$. As $f_0$ is onto,
\begin{equation}\label{eq:shells}
f_0(\Sph^n\setminus N_0)=\Sph^n\setminus N_1,\qquad f_0(\Sph^n\setminus N_1)=\Sph^n\setminus N_2 .
\end{equation}

\begin{lemma}\label{lem:once}
Let $x_0,\dots,x_m\in N_0$ with $x_{i+1}=f_0(x_i)$ for $0\le i<m$. Then at most one of the points $x_0,\dots,x_m$ lies in $E$.
\end{lemma}

\begin{proof}
Suppose that some $x_i$ lies in $E$, and let $j$ be the least such index. We may assume that $j<m$, and we show that $x_i\in Q_+\cup Q_-$ for $j<i\le m$. Recall that $D(x_i)<\varepsilon/2$ for all $i$, by \eqref{eq:tubes}, and that $D(x_{i+1})\ge2D(x_i)$, by Lemma~\ref{lem:fold}(d). First, by Lemma~\ref{lem:fold}(a) and (e),
\[
|x_{j+1}+e_1|=2|w(x_j)|=2|x_j|\le2D(x_j)/s_0\le D(x_{j+1})/s_0<\varepsilon/(2s_0)<s_0 .
\]
So $x_{j+1}\in B(-e_1,s_0)\subset Q_-$. If $j+2\le m$, then $x_{j+2}=2\tau(x_{j+1})-e_1$ by Lemma~\ref{lem:fold}(b), so
\[
|x_{j+2}-e_1|=2|x_{j+1}+e_1|\le2D(x_{j+1})/s_0\le D(x_{j+2})/s_0<s_0 ,
\]
and $x_{j+2}\in B(e_1,s_0)\subset Q_+$. Finally, if $j+2\le l<m$ and $|x_l-e_1|\le D(x_l)/s_0$, then $x_l\in B(e_1,s_0)\subset Q_+$, so $x_{l+1}=2x_l-e_1$ and
\[
|x_{l+1}-e_1|=2|x_l-e_1|\le2D(x_l)/s_0\le D(x_{l+1})/s_0<s_0 .
\]
By induction $x_l\in B(e_1,s_0)\subset Q_+$ for $j+2\le l\le m$.
\end{proof}

The reason is visible in the proof. A point of $E$ near $L$ is near the turning point $0$, in a cone about it. The turning point is mapped to the endpoint $-e_1$ and then to the endpoint $e_1$, which is a repelling fixed point at which $f_0$ is a single similarity, and this pushes the orbit away from $L$ along a ray which does not come back to the wedges.

\subsection{The trap}

\begin{lemma}\label{lem:trap}
Let $B'\subset\R^n$ be a closed ball and let $G\subset\Sph^n$ be an open set whose complement is a closed ball in $\R^n$ containing $B'$ in its interior. Let $p_0\in G\setminus\{\infty\}$ and $\varepsilon'>0$. Then there are a quasiconformal homeomorphism $\Psi_2\colon\Sph^n\to\Sph^n$ and a M\"obius map $\mu$ of $\Sph^n$ such that
\[
\Psi_2|_{B'}=\id,\qquad\Psi_2|_G=\mu|_G,\qquad\mu(G)\subset B(p_0,\varepsilon').
\]
\end{lemma}

\begin{proof}
Let $\iota(y)=p_0+(y-p_0)/|y-p_0|^2$ be the inversion in the unit sphere about $p_0$, an involution of $\Sph^n$ with $\iota(p_0)=\infty$. Since $p_0\notin\Sph^n\setminus G$, the sets $\iota(B')$ and $\iota(\Sph^n\setminus G)$ are closed balls in $\R^n$, say $\iota(B')=\overline B(y_0,s)$ and $\iota(\Sph^n\setminus G)=\overline{B''}$, and $\overline B(y_0,s)$ lies in the interior of $\overline{B''}$. Put $s'=\dist(y_0,\partial B'')>s$. A segment from $y_0$ to a point outside $\overline{B''}$ crosses $\partial B''$, so
\begin{equation}\label{eq:iotaG}
\iota(G)=\Sph^n\setminus\overline{B''}\subset\{y:|y-y_0|>s'\}\cup\{\infty\}.
\end{equation}
Fix $k_0$ with $0<k_0<1$ and $k_0\le s'/(|y_0-p_0|+1/\varepsilon')$, let $b=\log(s'/(k_0s))/\log(s'/s)>1$, and let
\[
\ell(u)=u\ \ (0\le u\le s),\qquad\ell(u)=s(u/s)^b\ \ (s\le u\le s'),\qquad\ell(u)=u/k_0\ \ (u\ge s').
\]
The choice of $b$ makes $\ell$ continuous at $s'$, and $\ell$ is an increasing homeomorphism of $[0,\infty)$. Let
\[
\Theta(y)=y_0+\ell(|y-y_0|)\frac{y-y_0}{|y-y_0|},\qquad\Theta(y_0)=y_0,\quad\Theta(\infty)=\infty .
\]
This is a homeomorphism of $\Sph^n$ which is locally bi-Lipschitz on $\R^n$ and smooth off the two spheres $|y-y_0|=s$ and $|y-y_0|=s'$. Where it is smooth, its derivative has the eigenvalue $\ell'(u)$ in the radial direction and $\ell(u)/u$ in the tangential directions, with $u=|y-y_0|$, and $u\ell'(u)/\ell(u)\in\{1,b\}$. So $\Theta$ is quasiconformal, with $K(\Theta)=b^{n-1}$. Moreover $\Theta=\id$ on $\overline B(y_0,s)$, and $\Theta=\Delta$ on $\{|y-y_0|\ge s'\}\cup\{\infty\}$, where $\Delta(y)=y_0+(y-y_0)/k_0$.

Put $\Psi_2=\iota\circ\Theta\circ\iota$ and $\mu=\iota\circ\Delta\circ\iota$. Then $\Psi_2$ is a quasiconformal homeomorphism of $\Sph^n$ and $\mu$ is a M\"obius map. On $B'$ we have $\Theta\circ\iota=\iota$, so $\Psi_2=\id$. On $G$ we have $\Theta\circ\iota=\Delta\circ\iota$ by \eqref{eq:iotaG}, so $\Psi_2=\mu$. If $y\in\iota(G)$ and $y'=\Delta(y)\ne\infty$, then $|y'-y_0|>s'/k_0$, so $|y'-p_0|>s'/k_0-|y_0-p_0|\ge1/\varepsilon'$ and $|\iota(y')-p_0|=1/|y'-p_0|<\varepsilon'$. Also $\iota(\infty)=p_0$. Hence $\mu(G)\subset B(p_0,\varepsilon')$.
\end{proof}

We now define the map $\Psi$ which is composed with $f_0$. Let $N'=\{D\le3\varepsilon/2\}$, so that $\overline{N_1}\subset N'\subset N_2$ by \eqref{eq:tubes}. The sets $\overline{N_1}$ and $N'$ are compact convex sets which contain $B(0,\varepsilon)$ and lie in $B(0,2)$. So their radial functions $\varrho_1<\varrho'$ on $\Sph^{n-1}$ are Lipschitz, and $\varrho'-\varrho_1\ge\varepsilon/2$ because $D$ is $1$-Lipschitz. For $\zeta\in\Sph^{n-1}$ let $h_\zeta$ be the increasing piecewise linear homeomorphism of $[0,\infty)$ with $h_\zeta(\lambda)=\lambda$ for $\lambda\le\varrho_1(\zeta)$ and for $\lambda\ge8$, and with $h_\zeta(\varrho'(\zeta))=4$. Its slopes lie between $1/2$ and $8/\varepsilon$. The functions $(\zeta,\lambda)\mapsto h_\zeta(\lambda)$ and $(\zeta,\lambda)\mapsto h_\zeta^{-1}(\lambda)$ are Lipschitz, because $\varrho_1$ and $\varrho'$ are Lipschitz, $\varrho'-\varrho_1\ge\varepsilon/2$ and $8-\varrho'\ge6$. Since $h_\zeta$ is the identity on $[0,\varepsilon]$, it follows that $\Psi_1(\lambda\zeta)=h_\zeta(\lambda)\zeta$, with $\Psi_1(\infty)=\infty$, is a bi-Lipschitz homeomorphism of $\R^n$, hence a quasiconformal homeomorphism of $\Sph^n$. It is the identity on $\overline{N_1}$ and on $\{|x|\ge8\}\cup\{\infty\}$, and it maps $N'$ onto $\overline B(0,4)$.

Let $\Psi_2$ and $\mu$ be given by Lemma~\ref{lem:trap} with
\[
B'=\overline B(0,2),\qquad G=\{|x|>3\}\cup\{\infty\},\qquad p_0=20e_1,\qquad\varepsilon'=s_0,
\]
and put
\[
\Psi=\Psi_2\circ\Psi_1,\qquad V=\mu(G),\qquad A_1(x)=2x-e_1 .
\]
Then $\Psi$ is a quasiconformal homeomorphism of $\Sph^n$ with the following properties.
\begin{enumerate}[label=\textup{(P\arabic*)}]
\item $\Psi=\id$ on $\overline{N_1}$, because $\overline{N_1}\subset B(0,2)$.
\item $\Psi(\Sph^n\setminus N_2)\subset V$. Indeed $\Psi_1$ maps $\Sph^n\setminus N_2\subset\Sph^n\setminus N'$ into $\{|x|>4\}\cup\{\infty\}\subset G$, where $\Psi_2=\mu$.
\item $\Psi=\mu$ on $\{|x|\ge8\}\cup\{\infty\}$.
\item $V$ is an open round ball with $\overline V\subset\overline B(p_0,s_0)\subset B(p_0,2s_0)$, by Lemma~\ref{lem:trap}. Moreover $B(p_0,2s_0)\subset Q_+$, because $Q_+$ is a cone which contains $B(e_1,s_0)$, so $f_0=A_1$ on $B(p_0,2s_0)$, and $A_1(B(p_0,2s_0))=B(39e_1,4s_0)\subset\{|x|>8\}$.
\end{enumerate}

\subsection{Proof of Theorem~\ref{thm:seg}}
Let $\hf=\Psi\circ f_0$. This is a quasiregular map of $\Sph^n$ of degree two with $\Br_{\hf}=\Br_{f_0}=\{z=0\}\cup\{\infty\}$. By \eqref{eq:tubes}, \eqref{eq:shells} and (P1)--(P4):
\begin{enumerate}[label=\textup{(\roman*)}]
\item $\hf=f_0$ on $N_0$, because $f_0(N_0)=N_1$.
\item $\hf(\Sph^n\setminus N_0)=\Psi(\Sph^n\setminus N_1)=\Sph^n\setminus N_1$, because $\Psi$ is a bijection which fixes every point of $N_1$.
\item $\hf(\Sph^n\setminus N_1)=\Psi(\Sph^n\setminus N_2)\subset V$.
\item $\hf=\mu\circ A_1$ on $B(p_0,2s_0)$, and $\hf(\overline V)\subset\mu(\overline B(39e_1,2s_0))$, which is a compact subset of $V=\mu(G)$.
\end{enumerate}
Since $L\subset N_0$ and $\Psi$ fixes every point of $L$, (i) and Lemma~\ref{lem:fold}(c) give $\hf(L)=L=\hf^{-1}(L)$ and the formula in (1). By (iv), $\mu\circ A_1$ is a M\"obius map which maps the closed round ball $\overline V$ into its interior. Such a map is a strict contraction of the hyperbolic metric of $V$, so it has a fixed point $p^*\in V$, and $\hf^k\to p^*$ uniformly on $\overline V$.

\emph{Orbits.} Let $x\in\Sph^n\setminus L$ and $x_i=\hf^i(x)$. Then $x_i\notin L$ for all $i$. As long as $x_0,\dots,x_i\in N_0$ we have $x_i=f_0^i(x)$ by (i), so $D(x_i)\ge2^iD(x)$ by Lemma~\ref{lem:fold}(d), while $D<\varepsilon/2$ on $N_0$. So there is a first $m\ge0$ with $x_m\notin N_0$. Then $x_{m+1}\notin N_1$ by (ii), $x_{m+2}\in V$ by (iii), and $x_i\in V$ for all $i\ge m+2$ by (iv). Here $x_m$ or $x_{m+1}$ may be the point $\infty$. This is covered by (ii) and (iii), which concern subsets of $\Sph^n$.

\emph{Uniform quasiregularity.} For a linear map $A$ of $\R^n$ with $\det A>0$ let $\dil(A)$ be the larger of $|A|^n/\det A$ and $\det A/\min_{|v|=1}|Av|^n$. Then $\dil(AA')\le\dil(A)\dil(A')$, $\dil(A)=1$ exactly when $A$ is a positive multiple of an orthogonal matrix, and $K(g)$ is the essential supremum of $\dil(Dg)$ for a quasiregular map $g$. Let $\Sigma_\Psi$ be a null set which contains $\infty$ and $\Psi^{-1}(\infty)$, and off which $\Psi$ is differentiable with positive Jacobian and $\dil(D\Psi)\le K(\Psi)$, and let
\[
\mathcal Z_0=\partial Q_+\cup\partial Q_-\cup\{\infty\}\cup f_0^{-1}(\Sigma_\Psi),\qquad\mathcal Z=\bigcup_{k\ge0}\hf^{-k}(\mathcal Z_0).
\]
The preimage of a null set under $f_0$ is a null set, by Lemma~\ref{lem:fold}(a), and the same holds for the quasiconformal map $\Psi$. So $\mathcal Z$ is a null set. Fix $x\in\R^n\setminus(\mathcal Z\cup L)$ and $k\ge1$, and let $m$ be as above. For each $i$ the map $f_0$ is differentiable at $x_i$ and $\Psi$ is differentiable at $f_0(x_i)$, so
\[
D\hf^k(x)=D\hf(x_{k-1})\cdots D\hf(x_0),\qquad D\hf(x_i)=D\Psi(f_0(x_i))\,Df_0(x_i).
\]
For $i<m$ we have $\hf=f_0$ near $x_i$, so $D\hf(x_i)$ is conformal unless $x_i\in E$, and by Lemma~\ref{lem:once} this happens for at most one $i<m$, where $\dil(D\hf(x_i))\le\sigma^{n-1}$. For $i=m$ and $i=m+1$ we have $\dil(D\hf(x_i))\le K(\Psi)\sigma^{n-1}$. For $i\ge m+2$ the point $x_i$ lies in $V$, where $\hf$ is a M\"obius map, so $D\hf(x_i)$ is conformal. Hence $\dil(D\hf^k(x))\le\sigma^{3(n-1)}K(\Psi)^2$. The map $\hf^k$ is quasiregular, being a composition of quasiregular maps, so
\[
K(\hf^k)\le\sigma^{3(n-1)}K(\Psi)^2\qquad\text{for all }k\ge1 ,
\]
and $\hf$ is uniformly quasiregular.

\emph{The Julia set.} Let $X\subset\Sph^n\setminus L$ be compact. Then $D$ is bounded below on $X\cap N_0$, so by the description of orbits there is $k_1$ with $\hf^{k_1}(X)\subset V$, and then $\hf^k\to p^*$ uniformly on $X$. Thus $\Sph^n\setminus L$ lies in the Fatou set, and it is the basin of the attracting fixed point $p^*$. On the other hand, suppose that the iterates of $\hf$ form a normal family near a point $x\in L$. A locally uniform limit of a subsequence is equal to $p^*$ on the complement of the nowhere dense set $L$, hence everywhere, while $\hf^k(x)\in L$ for all $k$ and $p^*\notin L$. This is impossible, so $\J(\hf)=L$. This proves (1) and (3).

For (2), each point of $L\setminus\{0\}$ lies in the open set $N_0\cap(Q_+\cup Q_-)$, on which $\hf=f_0$ is given by Lemma~\ref{lem:fold}(b), and $\Br_{\hf}=\{z=0\}\cup\{\infty\}$ meets $L$ only at $0$. Finally, if $h$ is a quasiconformal homeomorphism of $\Sph^n$, then $h\circ\hf\circ h^{-1}$ is uniformly quasiregular, with Julia set $h(\J(\hf))=h(L)$. \qed

\medskip
The map $\hf$ is consistent with Proposition~\ref{prop:arc}: it has degree two and one turning point, of local index two, and its endpoints are not branch points. The trap $V$ is a ball, and every compact subset of $\Sph^n\setminus L$ is eventually mapped into it. For a circle this is impossible, as we show in the next section.

\section{Traps, and an open question}\label{sec:remarks}

Parabolic basins of non-injective uqr maps do exist. For every $n\ge2$, \cite[Theorem 5.2]{HMM} constructs a uqr map whose Fatou set is a single completely invariant parabolic basin, with Cantor Julia set, and \cite{Fl} gives further non-injective examples. In all of these the parabolic point lies on the boundary of a conformal trap, a ball on which the map is M\"obius and which it maps into itself. The map of Theorem~\ref{thm:seg} has a trap of the same kind, around an attracting fixed point. For a circle Julia set there is no trap, and the reason is the linking class. The underlying fact does not require any knowledge of the Julia set.

\begin{proposition}\label{prop:notrap}
Let $f$ be uniformly quasiregular of degree $d\ge2$ on $\Sph^n$, $n\ge3$, and suppose that its Fatou set $\Omega$ is nonempty and connected. If $H_i(\Omega;\Q)$ is nonzero and finite dimensional for some $i\ge1$, then $f_*$ is an automorphism of $H_i(\Omega;\Q)$. Consequently $\Omega$ is a parabolic basin in the sense of Theorem~\ref{thm:HMM}(b), and if $B\subset\Omega$ is an open set such that every compact subset of $\Omega$ is mapped into $B$ by some iterate of $f$, then $B$ is not contained in a ball in $\Omega$.
\end{proposition}

\begin{proof}
The Julia set is completely invariant, so $\Omega$ is a completely invariant Fatou component, and $f|_\Omega\colon\Omega\to\Omega$ is proper of degree $d$, as in Lemma~\ref{lem:M}. Let $\alpha\in H^i(\Omega;\Q)$ with $f^*\alpha=0$. For every $\beta\in H^{n-i}_c(\Omega;\Q)$ we have
\[
d\,(\alpha\cup\beta)=f^*(\alpha\cup\beta)=f^*\alpha\cup f^*\beta=0 ,
\]
so $\alpha\cup\beta=0$. By Poincar\'e duality this says that $\alpha$ vanishes on $H_i(\Omega;\Q)$, so $\alpha=0$. Thus $f^*$ is injective on $H^i(\Omega;\Q)=\operatorname{Hom}(H_i(\Omega;\Q),\Q)$, which is finite dimensional. So $f^*$ is an automorphism, and so is $f_*$, of which it is the transpose.

Now let $x\in H_i(\Omega;\Q)$ be nonzero, and represent it by a cycle with compact support $X\subset\Omega$. Then $f^k_*x\ne0$ for all $k$, so no $f^k(X)$ lies in a ball contained in $\Omega$, in which every $i$-cycle bounds. This gives the statement about $B$, and it shows that no subsequence of the iterates converges locally uniformly on $\Omega$ to a constant in $\Omega$, so that case (a) of Theorem~\ref{thm:HMM} does not hold. Case (c) does not hold either, because $f|_\Omega$ is not injective, as in the proof of Theorem~\ref{thm:A}(3). So (b) holds, and $\Omega$ is a parabolic basin.
\end{proof}

By Alexander duality, $H_i(\Omega;\Q)\cong\check H^{n-1-i}(\J(f);\Q)$ for $1\le i\le n-2$. So the hypothesis of Proposition~\ref{prop:notrap} holds when $\J(f)$ is a circle in $\Sph^n$, $n\ge3$, where it gives the parabolic basin of Theorem~\ref{thm:A}(3) again. It fails for all the known examples: for arcs and discs, which have the cohomology of a point, for spheres of dimension $n-1$ and Cantor sets of spheres, where the Fatou set is not connected, for Cantor sets, where the homology is not finite dimensional, and for the whole sphere, where the Fatou set is empty.

Theorem~\ref{thm:main} leaves the following open. By that theorem, a circle as in the question contains no arc of bounded turning.

\begin{question}\label{q:main}
Is there a uniformly quasiregular map of $\Sph^n$, $n\ge3$, whose Julia set is a topological circle? If so, is the circle tame, hence unknotted, or wild at every point?
\end{question}

We expect the answer to the first question to be negative.

\subsection*{Acknowledgements}
Parts of this work, including the drafting of some arguments, were carried out with the assistance of Claude, an AI system developed by Anthropic. The authors have checked all arguments and take full responsibility for the content.

\end{document}